\documentclass[12pt,reqno]{amsart}
\usepackage[shortlabels]{enumitem}
\usepackage{mathtools,amssymb,mathrsfs}
\usepackage[sorted,initials,nobysame]{amsrefs}
\usepackage{etoolbox}
\usepackage{xcolor}
\definecolor{LinkBlue}{RGB}{20,61,132}
\usepackage[colorlinks,linkcolor=LinkBlue,urlcolor=LinkBlue]{hyperref}
\usepackage{orcidlink}
\usepackage{bookmark}

\usepackage{mathptmx}
\usepackage{microtype}

\allowdisplaybreaks[2]
\makeatletter
\renewcommand{\ar@hyperlink}{\format@cite}
\expandafter\patchcmd\csname\string\proof\endcsname{\itshape}{\bfseries}{}{
  \PackageError{P02_rewritten}{Could not set the proof heading font}{Check the amsart proof environment.}}
\makeatother

\usepackage[T1,OT1]{fontenc}

\theoremstyle{plain}
\newtheorem{theorem}{Theorem}[section]
\newtheorem{proposition}[theorem]{Proposition}
\newtheorem{lemma}[theorem]{Lemma}

\theoremstyle{definition}
\newtheorem{definition}[theorem]{Definition}
\newtheorem{example}[theorem]{Example}
\theoremstyle{plain}
\numberwithin{equation}{section}

\newcommand{\R}{\mathbb R}
\newcommand{\E}{\mathbb E}
\renewcommand{\P}{\mathbb P}
\newcommand{\SMR}{\mathbf{SMR}}
\newcommand{\ga}{\gamma}
\newcommand{\xiutingORCID}{0009-0008-5074-0177}
\newcommand{\authorORCID}{0000-0003-1514-3795}

\hypersetup{pdfstartview={},pdftitle={Optimal noise and trace spaces for stochastic maximal regularity},pdfauthor={Xiuting Li and Lei Zhang},pdfsubject={Stochastic maximal regularity for additive noise}}

\setlist[enumerate]{label=(\arabic*)}

\begin{document}
\title[Stochastic maximal regularity and trace spaces]{Optimal noise and trace spaces for stochastic maximal regularity}
\author[Xiuting Li]{Xiuting Li\texorpdfstring{\textsuperscript{\orcidlink{\xiutingORCID}}}{}}
\address[Xiuting Li]{Department of Mathematics and Statistics, College of Informatics\\
  Huazhong Agricultural University, Wuhan 430070, China}
\email{\nolinkurl{xtingli@mail.hzau.edu.cn}}
\author[Lei Zhang]{Lei Zhang\texorpdfstring{\textsuperscript{\orcidlink{\authorORCID}}}{}}
\address[Lei Zhang]{School of Mathematics and Statistics, Huazhong University of Science and Technology\\
  Hubei Key Laboratory of Engineering Modeling and Scientific Computing\\
  Luoyu Road 1037, Wuhan 430074, China}
\email{\nolinkurl{lei_zhang@hust.edu.cn}}
\date{\today}

\begin{abstract}
We characterize the noise spaces for which
$\mathrm du+Au\,\mathrm dt=f\,\mathrm dt+g\,\mathrm dW$, $u(0)=0$,
has stochastic maximal $L^p$-regularity on finite intervals.
Here $A$ is closed and densely defined on a Banach space $X$ of
martingale type two, and $W$ is a cylindrical Brownian motion on a
nonzero real Hilbert space. Deterministic maximal regularity is
necessary. Assuming it holds, let $C$ be a shift of $A$ such that
$-C$ generates an exponentially stable analytic semigroup.

For $2<p<\infty$, we assume that $X$ is UMD and satisfies an
$R$-boundedness condition for stochastic interval averages.
The largest noise space is then the space of $x\in X$ for which
$r\mapsto Ce^{-rC}x$ belongs to $\gamma(L^2(\R_+);X)$.
It contains $E=[X,D(A)]_{1/2}$ and yields both spatial and fractional
time regularity for every power weight $t^\kappa$ with
$0\leq\kappa<p/2-1$.

At $p=2$, the largest noise space and the smallest continuous trace
space for the full solution are both $R=(X,D(A))_{1/2,2}$.
Even with $f=0$, a maximal estimate in $E$ for noise in $E$ requires
$R\hookrightarrow E$. We construct a Fourier multiplier for which
$E\subsetneq R$ and a stochastic convolution with noise in $E$ has
no continuous $E$-valued version. 

Especially, on scalar $L^q$ spaces with $2<q<\infty$,
our criteria for $E$ resolves the Problem~2 of Agresti and Veraar
[\emph{NoDEA}~32 (2025), article~123]
on finite intervals.
\end{abstract}
\maketitle

\section{Introduction}\label{sec:introduction}

Does additive Brownian noise impose any further condition on an
operator that already has deterministic maximal regularity? Consider
\begin{equation}\label{eq:linear-spde}
 \mathrm du(t)+Au(t)\,\mathrm dt
      =f(t)\,\mathrm dt+g(t)\,\mathrm dW(t),\quad u(0)=0,
\end{equation}
on a finite interval $[0,T]$, where $A$ is closed and densely defined
on a real or complex Banach space $X$ and $W$ is a cylindrical Brownian
motion on a real Hilbert space $U$.

When $g=0$, maximal $L^p$-regularity means that $u'$ and $Au$ have
the same $L^p$ integrability as $f$. In the presence of noise the
spatial estimate takes the form
\[
 \|u\|_{\mathbb L^p_T(D(A))}
 \lesssim_T \|f\|_{\mathbb L^p_T(X)}
       +\|g\|_{\mathbb L^p_T(\gamma(U,E))},
 \quad E=[X,D(A)]_{1/2},
\]
where $\mathbb L^p_T(Y)=L^p(\Omega\times(0,T);Y)$ and $D(A)$ carries
the graph norm. For scalar Brownian motion, $\gamma(\R,E)$ is simply
$E$. The time estimate for $p>2$ gives $\theta$ derivatives in time
with values in $[X,D(A)]_{1-\theta}$ for each $0<\theta<1/2$. At
$p=2$ it requires continuous $E$-valued paths for the full solution
and an $L^2$ bound on its supremum norm.

On scalar $L^q$ spaces with $2<q<\infty$, Agresti and Veraar
\cite{AV25}*{Problem~2, p.~129, and the last sentence of Definition~3.8}
ask which sectorial operators of angle less than $\pi/2$ yield a
unique strong solution satisfying both estimates. For $2<p<\infty$,
a bounded $H^\infty$ calculus of angle less than $\pi/2$ suffices
\cites{NVW12,AV25}. We prove that \emph{deterministic maximal
regularity is necessary and sufficient} in this range, even for
the weighted estimates below. We also determine how far one can
enlarge the noise space beyond $E$ without losing either estimate.

For $p=2$ and $U\ne\{0\}$, both estimates hold precisely when $A$
has deterministic maximal $L^2$-regularity and $E$ coincides with
$R=(X,D(A))_{1/2,2}$ with equivalent norms. Concentrating the noise
near time zero shows that the spatial estimate forces $E\hookrightarrow R$.
The converse inclusion follows by prescribing the terminal value of
a deterministic solution. It is less clear whether this obstruction
persists when $f=0$. We show that the noise alone detects it.

\subsection{Main results}\label{sec:main-results}
Write $X_0=X$, $X_1=D(A)$ and $X_\eta=[X_0,X_1]_\eta$ for
$0<\eta<1$, so $E=X_{1/2}$. On intervals starting at $a$ the weight is
$(t-a)^\kappa$. We call $(p,\kappa)$ \emph{admissible} if
\[
 2<p<\infty,\quad 0\leq\kappa<p/2-1,
 \quad\text{or}\quad (p,\kappa)=(2,0).
\]
For a Banach space $F\hookrightarrow X$ we write
$(A,0)\in\SMR_{p,\kappa}(F)$ for existence and uniqueness of strong
solutions with the weighted spatial estimate on stopped intervals
and noise in $\gamma(U,F)$. For $p>2$, $\SMR^\bullet_{p,\kappa}(F)$
also requires the time estimate on deterministic subintervals
(Subsection~\ref{sec:notation-classes}). The zero in $(A,0)$ indicates
additive noise. We omit $F$ when $F=E$.

We call $C=A+\omega I$ a \emph{stable shift} if $\omega>0$, $C$ is
invertible and sectorial of angle less than $\pi/2$, and
$S_C(r)=e^{-rC}$ is exponentially stable. For any such operator $C$ set
\[
 J_Cx(r)=CS_C(r)x,\quad
 G_C=\{x\in X:J_Cx\in\gamma(L^2(\R_+);X)\},
 \quad \|x\|_{G_C}=\|x\|_X+\|J_Cx\|_\gamma .
\]
We interpret the orbit as an integral operator, initially on
$C_c^\infty(0,\infty)$. The space $G_C$ is independent of the
stable shift up to equivalent norms (Subsection~\ref{p2r:known-orbit}).

For $p>2$ we assume an $R$-bound for stochastic convolutions with
normalized interval kernels. This condition, denoted by $(S_{p_0})$
in Definition~\ref{def:stochastic-convolution-condition}, concerns
only $X$ and holds on every scalar $L^q$ space with $2<q<\infty$.

\begin{theorem}\label{p2r:main}
Let $X$ be a UMD space of type two satisfying $(S_{p_0})$ for some
$2<p_0<\infty$, and let $A$ be closed and densely defined on $X$.
For every Banach space $F\hookrightarrow X$ the following are equivalent.
\begin{enumerate}
\item $(A,0)\in\SMR_{p,\kappa}(F)$ for some admissible pair with $p>2$.
\item Some stable shift $C$ of $A$ is $R$-sectorial of angle less
than $\pi/2$ and, if $U\ne\{0\}$, $F\hookrightarrow G_C$.
\item $(A,0)\in\SMR^\bullet_{p,\kappa}(F)$ for every admissible pair with $p>2$.
\end{enumerate}
Every stable shift $C$ of $R$-sectorial angle less than $\pi/2$
satisfies $E\hookrightarrow G_C$.
\end{theorem}

The $R$-sectoriality condition in (2) is equivalent to deterministic maximal
$L^r$-regularity on finite intervals for one, or equivalently every,
$1<r<\infty$ \cites{Weis01,KW04}. Thus for $F=E$ the deterministic
condition alone suffices. For nonzero $U$, $G_C$ is the largest
admissible noise space in the sense of continuous inclusion. No
geometric hypothesis on $F$ is needed. In Proposition~\ref{p2fe:main}
we have $E\subsetneq G_C$. Example~\ref{ex:mixed-norm}
shows why one also needs a hypothesis on $X$ beyond UMD and type two,
even for an operator with a bounded $H^\infty$ calculus of angle zero.

At $p=2$ we need only martingale type two and can vary the noise
space $F$ and trace space $Z$ independently. Write $\SMR_{2,0}(F)$
for the spatial class with noise in $\gamma(U,F)$ and
$\SMR^\bullet_{2,0}(F,Z)$ when the full solution also satisfies the
continuous-trace estimate in $Z$. For $F=Z=E$ we omit the arguments.
Here $\hookrightarrow$ denotes continuous inclusion, and $F$ and $Z$
have the same scalar field as $X$.

\begin{theorem}\label{p2:endpoint-original}
Let $X$ have martingale type two and let $A$ be closed and densely
defined on $X$. For any Banach spaces $F,Z\hookrightarrow X$ the
following hold.
\begin{enumerate}
\item $(A,0)\in\SMR_{2,0}(F)$ if and only if $A$ has deterministic
maximal $L^2$-regularity on finite intervals and, whenever
$U\ne\{0\}$, one has $F\hookrightarrow R$.
\item $(A,0)\in\SMR^\bullet_{2,0}(F,Z)$ if and only if
$(A,0)\in\SMR_{2,0}(F)$ and $R\hookrightarrow Z$.
\item Suppose $U\ne\{0\}$ and $A$ has deterministic maximal
$L^2$-regularity. If for some $T>0$ the estimate
\[
 \left\|\int_0^\cdot e^{-(\cdot-s)A}g(s)\,\mathrm dW_s\right\|_
 {L^2(\Omega;\mathcal C([0,T];E))}
 \leq C_T\|g\|_{\mathbb L^2_T(\gamma(U,E))}
\]
holds for all progressively measurable $g$ of finite norm, then
$R\hookrightarrow E$. Under the spatial assumption
$(A,0)\in\SMR_{2,0}(E)$, this estimate is equivalent to $E=R$.
\end{enumerate}
\end{theorem}

In particular, under deterministic maximal $L^2$-regularity and for
$U\ne\{0\}$, $R$ is both the largest admissible noise space and the
smallest admissible trace space. Once the spatial estimate holds
for noise in $E$, part~(3) allows us to test the full trace estimate
in $E$ by setting $f=0$ on a single interval.

The next theorem answers Problem~2 of \cite{AV25} on finite intervals
and also covers operators that become sectorial after a shift.

\begin{theorem}[Answer to Problem~2]\label{cor:scalar-problem}
Let $X=L^q(\mathcal O,\mu)$ with $2<q<\infty$ and let $A$ be closed
and densely defined on $X$. Consider the condition
\begin{equation}\label{eq:shifted-criterion}
 \text{$A+\omega I$ is $R$-sectorial of angle less than $\pi/2$ for some $\omega>0$.}
\end{equation}
\begin{enumerate}
\item For every admissible pair $(p,\kappa)$ with $p>2$,
\[
 (A,0)\in\SMR_{p,\kappa}
 \quad\Longleftrightarrow\quad\eqref{eq:shifted-criterion}
 \quad\Longleftrightarrow\quad (A,0)\in\SMR^\bullet_{p,\kappa}.
\]
\item If $U\ne\{0\}$, then
\[
 \begin{aligned}
 (A,0)\in\SMR_{2,0}
   &\ \Longleftrightarrow\ \eqref{eq:shifted-criterion}
               \ \text{and}\ E\hookrightarrow R,\\
 (A,0)\in\SMR^\bullet_{2,0}
   &\ \Longleftrightarrow\ \eqref{eq:shifted-criterion}
               \ \text{and}\ E=R.
 \end{aligned}
\]
If $U=\{0\}$, the spatial criterion is \eqref{eq:shifted-criterion}
alone, and the additional condition for $\SMR^\bullet_{2,0}$ is
$R\hookrightarrow E$.
\end{enumerate}
\end{theorem}

We prove Theorem~\ref{cor:scalar-problem} at the end of
Section~\ref{sec:endpoint}. The examples in Section~\ref{sec:examples}
explain why the choice of interpolation space matters in both ranges of $p$.

For $p>2$ and noise in $E$, van Neerven, Veraar and Weis
\cite{NVW12} obtained both estimates on scalar $L^q$
over a $\sigma$-finite measure space under a bounded
$H^\infty$ calculus assumption, as stated in
\cite{AV25}*{Theorem~3.14}. The transfer theorem of Portal and Veraar
\cite{PV19}*{Theorem~3.9} combines deterministic maximal regularity
with a stochastic estimate for a reference operator having the same
domain and shifted square-root domain $E$. For this input
Theorem~\ref{p2r:main} gives the estimates directly from the resolvent of $A$ and the
geometry of $X$. In Proposition~\ref{r2:nonhinfty} this criterion
applies although no positive shift of $A$ has a bounded $H^\infty$
calculus of angle less than $\pi/2$.

A different formulation uses $D(C^{1/2})$ in place of $E$.
Let $C=A+\omega I$ be a stable shift. If $v$ is the
stochastic convolution for $C$ with scalar Brownian motion and
$X$-valued coefficient $G$, then $u=C^{-1/2}v$ has coefficient
$g=C^{-1/2}G$ in $D(C^{1/2})$ and $Cu=C^{1/2}v$ whenever either side
is defined. This formulation appears in \cite{LVVW26}*{Section~2.2}
and in the square-function criterion announced by Weis
\cite{Weis14}*{p.~862, (6)}. Proposition~\ref{p2:static-theorem}
gives a criterion for general noise spaces at $p=q$ on scalar $L^q$
under an $R$-bound on the semigroup.

The distinction between the fractional power domain and $E$ affects
the conclusion even on $L^q(0,1)$. For the invertible operator $A$ in
Proposition~\ref{p2ef:separation}, built from the Hilbert space example
of \cite{AV20}*{Proposition~5.4}, both estimates with input in $E$
hold for every $p>2$. The bound for $A^{1/2}v$ in
\eqref{p2ef:fractional} fails even for constant deterministic $G$.

At $p=2$, Brze\'zniak \cite{Brz95}*{(4.10)} proved a finite-interval
estimate for noise in $R$ on spaces of martingale type two. For
related work of Da Prato and Lunardi \cite{DPL98}, see
\cite{NVW12}*{Sections~7.2--7.3}. On UMD spaces of type two, Lorist
and Veraar \cite{LV21}*{Theorem~8.8} obtained spatial estimates for
this input, including weighted bounds for $p>2$.

The endpoint trace requires separate consideration. For the drift,
Agresti and Veraar \cite{AV25}*{Remark~3.10} invoke the deterministic
trace theorem \cite{AV25}*{Proposition~2.1(1)}, which yields continuity
in $R$. Definition~3.8 of that paper asks for continuity in $E$.
Theorem~\ref{p2:endpoint-original}(2)--(3) shows that the drift and
the stochastic convolution each require $R\hookrightarrow E$ when
$U\ne\{0\}$. For the stochastic term we adapt a stopped Brownian
motion argument of Veraar and van Winden \cite{VvW26}.
For the Fourier multiplier in Proposition~\ref{p2fe:main} we have
$E\subsetneq R=G_A$. The spatial estimate holds at $p=2$, yet even
with $f=0$ the solution can fail to have a continuous $E$-valued
version. The opposite inclusion $E\hookrightarrow R$ can also fail,
as Proposition~\ref{r2:nonhinfty} shows.

Readers familiar with these classes may skip to the proof strategy
in Subsection~\ref{sec:proof-strategy}.

\subsection{Preliminaries}\label{sec:notation-classes}\label{p2r:remark}
For real $X$ we impose sectoriality on the complexification and
take $X_\eta$ to be the real subspace of
$[X_{\mathbb C},(X_1)_{\mathbb C}]_\eta$ fixed by conjugation.
For any real $\omega$, the graph norms of $A$ and $C=A+\omega I$
are equivalent, so that, up to equivalence of norms,
\[
 [X,D(C)]_{1/2}=E,\quad (X,D(C))_{1/2,2}=R.
\]

To define the solution classes, fix a filtered probability space
$(\Omega,\mathcal F,(\mathcal F_t)_{t\geq0},\P)$ satisfying the usual
conditions and carrying $W$. For $0\leq a<T$ put
$w_\kappa^a(t)=(t-a)^\kappa$ for $t>a$. Given a stopping time
$\tau$ with values in $[a,T]$, write
\[
 \|h\|_{p,\kappa;Y}^{a,\tau}
 =\left(\E\int_a^\tau\|h(t)\|_Y^p w_\kappa^a(t)\,\mathrm dt\right)^{1/p}.
\]
All inputs are progressively measurable in the strong sense.
We allow any Banach space $F\hookrightarrow X$ throughout.
The data norm is
\[
 D_{p,\kappa}^{a,\tau}(f,g;F)
    =\|f\|_{p,\kappa;X}^{a,\tau}
       +\|g\|_{p,\kappa;\gamma(U,F)}^{a,\tau}.
\]
Admissibility ensures $L^p(a,T,w_\kappa^a)\hookrightarrow L^2(a,T)$
by H\"older's inequality, since $2\kappa/(p-2)<1$ if $p>2$.
Thus data of finite norm meet the integrability requirements below.

\begin{definition}\label{def:strong-solution}
Suppose $X$ has martingale type two and the data satisfy
$f\in L^1(a,\tau;X)$ and $g\in L^2(a,\tau;\gamma(U,F))$ almost surely.
A progressively measurable $X$-valued process $u$ is a \emph{strong
solution} on $[a,\tau]$ with zero initial value if almost surely
$u\in\mathcal C([a,\tau];X)\cap L^2(a,\tau;X_1)$ and
\[
 u(t)+\int_a^t Au(s)\,\mathrm ds
   =\int_a^t f(s)\,\mathrm ds+\int_a^t g(s)\,\mathrm dW_s
 \quad(a\leq t\leq\tau).
\]
The stochastic integral is taken in $X$ via the inclusion
$\gamma(U,F)\hookrightarrow\gamma(U,X)$.
\end{definition}

\begin{definition}\label{def:smr-spatial}
For an admissible pair $(p,\kappa)$ we write
$(A,0)\in\SMR_{p,\kappa}(F)$ if for each $T>0$, every deterministic
$a\in[0,T]$, every stopping time $a\leq\tau\leq T$ and all data
of finite norm, there is a unique strong solution and
\begin{equation}\label{eq:smr-spatial}
  \|u\|_{p,\kappa;X_1}^{a,\tau}
       \leq C_T D_{p,\kappa}^{a,\tau}(f,g;F).
\end{equation}
We write $\SMR_{p,\kappa}$ when $F=E$.
The constants may depend on the spaces, operator and exponents, but
are uniform in $a,\tau,f,g$. Uniqueness is up to indistinguishability.
\end{definition}

For a deterministic interval $[a,b]\subseteq[0,T]$, $a<b$, we set
\[
 H^{\theta,p}(a,b,w_\kappa^a;Y)
  =[L^p(a,b,w_\kappa^a;Y),W^{1,p}(a,b,w_\kappa^a;Y)]_\theta,
  \quad 0<\theta<1,
\]
where the weighted Sobolev norm includes the $L^p$ norms of both
the function and its weak derivative. We write $\mathcal C([a,b];Y)$
for the space of continuous functions with the supremum norm.

\begin{definition}\label{def:smr-time}
For each $T>0$ we require the following time estimates uniformly
over all deterministic intervals $[a,b]\subseteq[0,T]$ with $a<b$
and all data of finite norm.
\begin{enumerate}
\item For $p>2$, $(A,0)\in\SMR^\bullet_{p,\kappa}(F)$ means that
$(A,0)\in\SMR_{p,\kappa}(F)$ and for every $0<\theta<1/2$,
\[
 \|u\|_{L^p(\Omega;H^{\theta,p}(a,b,w_\kappa^a;X_{1-\theta}))}
   \leq C_{T,\theta}D_{p,\kappa}^{a,b}(f,g;F).
\]
\item At $p=2$, $(A,0)\in\SMR^\bullet_{2,0}(F,Z)$ means that
$(A,0)\in\SMR_{2,0}(F)$ and the full solution has a continuous
$Z$-valued version satisfying
\[
 \|u\|_{L^2(\Omega;\mathcal C([a,b];Z))}
     \leq C_T D_{2,0}^{a,b}(f,g;F).
\]
\end{enumerate}
\end{definition}

With $F=E$ and, at $p=2$, $Z=E$, these definitions agree with
\cite{AV25}*{Definitions~3.6--3.8} for zero initial value and additive
noise. For $1<r<\infty$, we say that $A$ has \emph{deterministic
maximal $L^r$-regularity} on finite intervals if, for every $T>0$ and
$f\in L^r(0,T;X)$, the problem $v'+Av=f$, $v(0)=0$, has a unique
solution in $W^{1,r}(0,T;X)\cap L^r(0,T;X_1)$ and the solution map
into this intersection is bounded.

The geometric assumptions on $X$ depend on the exponent.
At $p=2$ we use martingale type two, whereas for $p>2$ we use
the UMD property and type two together with the convolution bound
in Definition~\ref{def:stochastic-convolution-condition}.

\begin{definition}\label{def:space-properties}
Let $(\varepsilon_j)$ be independent Rademacher signs.
\begin{enumerate}
\item A Banach space $Y$ has \emph{type two} if
$\E_\varepsilon\|\sum_j\varepsilon_j y_j\|_Y^2
 \leq K^2\sum_j\|y_j\|_Y^2$
for all finite families in $Y$. It has \emph{martingale type two}
(M-type~2) if
$\E\|\sum_j d_j\|_Y^2\leq M^2\sum_j\E\|d_j\|_Y^2$
for all finite sequences of square-integrable $Y$-valued martingale
differences.
\item The space $Y$ is \emph{UMD} if for some $1<s<\infty$,
all finite sequences of $Y$-valued $L^s$ martingale differences and
all deterministic signs $\epsilon_j$,
\[
 \Big\|\sum_j\epsilon_j d_j\Big\|_{L^s(\Omega;Y)}
 \leq\beta_{s,Y}\Big\|\sum_j d_j\Big\|_{L^s(\Omega;Y)}.
\]
The martingale inequalities are uniform over filtered probability
spaces.
\end{enumerate}
\end{definition}

The UMD inequality then holds for every $1<s<\infty$
\cite{NVW07}. A UMD space of type two has martingale type two
\cite{VW11}*{Remark~2.2}. Martingale type two in turn implies
type two by taking $d_j=\varepsilon_jy_j$.

\begin{definition}\label{def:gamma-radonifying}
For a real Hilbert space $H$ and a Banach space $Y$, let
$\gamma(H,Y)$ be the completion of the finite-rank operators
$B\colon H\to Y$ in the norm
\[
 \|B\|_{\gamma(H,Y)}
    =\left(\E_\gamma\Big\|\sum_j\gamma_j Bh_j\Big\|_Y^2\right)^{1/2},
\]
where $(h_j)$ is an orthonormal basis of $(\ker B)^\perp$ and the
$\gamma_j$ are independent standard real Gaussians. For complex $Y$
we use its underlying real space in stochastic integration.
\end{definition}

We identify a function $\Phi$ with the operator represented by
$\varphi\mapsto\int\varphi(r)\Phi(r)\,\mathrm dr$ whenever this
map extends to a $\gamma$-radonifying operator on $L^2$. We use
the ideal property
$\|B_1TB_0\|_\gamma\leq\|B_1\|\|T\|_\gamma\|B_0\|$
for bounded maps between the corresponding Banach and Hilbert spaces.

Theorem~\ref{p2r:main} uses $R$-boundedness twice, for the scaled
resolvents of a shift of $A$ and for stochastic convolutions with
normalized interval kernels.

\begin{definition}\label{def:r-boundedness}
A family $\mathscr T\subseteq\mathcal L(Y_0,Y_1)$ is \emph{$R$-bounded}
if for some $K<\infty$ and all finite choices of $T_j\in\mathscr T$
and $y_j\in Y_0$,
\[
 \E_\varepsilon\Big\|\sum_j\varepsilon_jT_jy_j\Big\|_{Y_1}^2
 \leq K^2\E_\varepsilon\Big\|\sum_j\varepsilon_jy_j\Big\|_{Y_0}^2.
\]
We write $\mathcal R(\mathscr T)$ for the least such $K$.
\end{definition}

\begin{definition}\label{def:operator-conditions}
Put $\Sigma_\phi=\{z\ne0:|\arg z|<\phi\}$. A closed, densely defined
operator $C$ is \emph{$R$-sectorial of angle less than $\pi/2$}
if for some $0<\phi<\pi/2$,
$\sigma(C)\subseteq\overline{\Sigma_\phi}$ and the family
$\{z(z-C)^{-1}:z\notin\overline{\Sigma_\phi}\}$ is $R$-bounded.
The infimum of such angles $\phi$ is the $R$-sectorial angle.
\end{definition}

\begin{definition}\label{def:stochastic-convolution-condition}
Let $X$ be UMD of type two and let $2<p_0<\infty$. On an auxiliary
filtered probability space carrying a real Brownian motion $\beta$,
set
\[
 h_d(r)=d^{-1/2}\mathbf1_{(0,d)}(r),\quad
 (\mathcal I_dG)(t)=\int_0^t h_d(t-s)G(s)\,\mathrm d\beta_s
 \quad(d>0).
\]
We say that $X$ satisfies $(S_{p_0})$ if the family
$\{\mathcal I_d:d>0\}$ is $R$-bounded as a family of operators from
the progressively measurable subspace of
$L^{p_0}(\Omega_\beta\times\R_+;X)$ to
$L^{p_0}(\Omega_\beta\times\R_+;X)$.
\end{definition}

This condition is independent of the auxiliary stochastic basis.
If it holds for one $p_0>2$, it holds for every finite $p_0>2$
\cite{LVVW26}*{Lemma~4.2 and Corollary~4.8}.

\subsection{Proof strategy}\label{sec:proof-strategy}
To recover deterministic maximal regularity from the spatial
estimate, we take $g=0$ and support the drift away from the initial
time, where the weight is comparable to a positive constant.
For the converse, deterministic maximal regularity and an
exponential change of variables allow us to work with an invertible
shift $C=A+\omega I$ such that $S_C(t)=e^{-tC}$ is an exponentially
stable analytic semigroup.

For $p>2$, a constant rank-one noise coefficient tests the Gaussian
norm of the orbit $CS_C(\cdot)x$. Resolvent regularization lets us
perform this test without assuming density of $F\cap D(C)$ in $F$.
Conversely, we work on $G_C$ itself. The square-function theory of
Kalton, Lorist and Weis \cite{KLW23} gives $E\hookrightarrow G_C$.
To pass from a fixed vector to the stochastic convolution one must
estimate $CS_C(r)h(t-r)$, where the input now varies with the lag $r$.
The pointwise bound $\|CS_C(r)\|_{G_C\to X}\lesssim r^{-1/2}$ is
too singular to square and integrate at zero.

The key step in Section~\ref{sec:spatial} is
Lemma~\ref{p2:sampling}. We first use the semigroup law on disjoint
intervals to control the sequence $(T_jx)_{j\geq1}$ in a Gaussian
norm, where $T_j=\sqrt{\delta_j}\,CS_C(\delta_j/2)$ and
$\delta_j=2^{-j}$. A second use of the semigroup law gives
\[
 CS_C(r)h(t-r)=S_C(r-\delta_j/2)\,\delta_j^{-1/2}T_jh(t-r),
 \quad \delta_j<r<2\delta_j.
\]
Condition $(S_{p_0})$ controls the averages of the translated
coordinates $T_jh(t-r)$, and $R$-sectoriality controls the remaining
semigroup factors. Exponential decay handles $r\geq1$.
This gives an unweighted kernel estimate at $p_0$, from which
weighted extrapolation \cite{LV21} and stochastic integration yield
the spatial estimate.

Section~\ref{sec:temporal} applies the same lemma to
$r^{-\theta}S_C(r)$ with values in $X_{1-\theta}$. A mixed derivative
estimate in $r$ and a scalar Hardy inequality supply the orbit bound.
Volterra factorization yields the time estimate and completes the
proof of Theorem~\ref{p2r:main}.

At $p=2$, Section~\ref{sec:endpoint} uses the Bochner norm
\[
 \|r\mapsto CS_C(r)x\|_{L^2(\R_+;X)}\simeq\|x\|_R.
\]
Extending these orbits by zero and translating them in
$L^2(\R;X)$ gives a single martingale whose terminal value controls
the spatial norm of the stochastic convolution and whose maximal
function controls its continuous $R$-valued trace. To test continuity
in $E$ with noise alone, we evaluate a Poisson semigroup along a
Brownian path stopped at zero.
Section~\ref{sec:examples} gives the examples separating the criteria.
Appendix~\ref{p2ao:section} provides a direct proof of the Gaussian
orbit estimate.

\section{From Gaussian orbits to spatial regularity}\label{sec:gaussian-orbit}\label{sec:spatial}

\subsection{The Gaussian orbit estimate}\label{p2r:known-orbit}

We call an operator family \emph{$\gamma$-bounded} if the $R$-bound
holds with independent standard Gaussians in place of signs. The
corresponding resolvent condition defines $\gamma$-sectoriality.
Every $R$-bounded family is $\gamma$-bounded, as is seen by conditioning
on the moduli of the Gaussians. The Gaussian and Rademacher definitions
of type two are equivalent.

For complex interpolation and Fourier analysis we also use complex
Hilbert spaces, with normalized circular Gaussians $(g_j+ig'_j)/\sqrt2$
formed from independent standard real Gaussians. Conditioning on the
$g_j$ and using the triangle inequality in the reverse comparison give
equivalent norms on the same columns. A kernel $h$ on $(I,\mu)$ acts on
complex $L^2(I,\mu)$ by $\varphi\mapsto\int_I\varphi h\,\mathrm d\mu$. Thus a
scalar operator on the kernel acts by precomposition with its transpose,
which has the norm of the Hilbert adjoint and agrees with it for real
kernels. For stochastic integration the Hilbert spaces are real.

\begin{proposition}\label{p2ao:automatic}
Let $X$ have type two and let $C$ be a densely defined, invertible,
$\gamma$-sectorial operator on $X$ of angle less than $\pi/2$. Give
$X_1=D(C)$ the norm $\|Cy\|_X$ and put $E=[X,X_1]_{1/2}$. Then
\begin{equation}\label{p2ao:automatic-orbit}
 \|t\mapsto Ce^{-tC}x\|_{\ga(L^2(\mathbb R_+);X)}
       \leq K_C\|x\|_E,\quad x\in E.
\end{equation}
This applies in particular to invertible $R$-sectorial operators of
angle less than $\pi/2$ on UMD spaces of type two.
\end{proposition}

\begin{proof}
We use the interpolation and square-function theorems of Kalton,
Lorist and Weis \cite{KLW23}. Appendix~\ref{p2ao:section} gives a
second proof that replaces the identification of interpolation
spaces below by a periodic complex interpolation argument and
maximal $\gamma$-regularity.

First suppose that $X$ is complex. Since $C\colon X_1\to X$ is an onto
isometry, both spaces have type two. Invertibility identifies them
with the homogeneous domain spaces of orders one and zero, respectively.
The operator $C$ is almost $\gamma$-sectorial by
\cite{KLW23}*{Proposition~4.2.1}. Thus
\cite{KLW23}*{Theorems~3.4.4(ii), 5.3.4 and 5.3.8} yield, as subspaces of $X$,
\[
 E=[X,X_1]_{1/2}\hookrightarrow (X,X_1)^\gamma_{1/2}
       = H^\gamma_{1/2,C}.
\]
To compute the last norm, choose a $\gamma$-sectorial angle
$\sigma<\pi/2$ strictly above the infimum of such angles. Then
$\psi(z)=z^{1/2}e^{-z}$ belongs to $H^1(\Sigma_\sigma)$, since
$|\psi(z)|\leq |z|^{1/2}e^{-|z|\cos\sigma}$. At order $1/2$ the core
in \cite{KLW23}*{Section~5.3} can be taken to be $D(C^2)$.
For $x$ in this core, $C^{1/2}x\in D(C)\cap\operatorname{Ran}(C)$, so
the change of symbol in \cite{KLW23}*{Proposition~5.1.4} gives
\begin{align*}
 \|x\|_{H^\gamma_{1/2,C}}
 &\simeq \|t\mapsto\psi(tC)C^{1/2}x\|_{\gamma(L^2(\mathrm dt/t);X)}\\
 &=\|t\mapsto\sqrt t\,Ce^{-tC}x\|_{\gamma(L^2(\mathrm dt/t);X)}
  =\|t\mapsto Ce^{-tC}x\|_{\gamma(L^2(\mathrm dt);X)} .
\end{align*}
The last equality follows by precomposition with the unitary
$\varphi\mapsto\sqrt t\,\varphi$ from $L^2(\mathrm dt)$ to $L^2(\mathrm dt/t)$.

Resolvent approximation gives density of $D(C^2)$ in $X_1$, hence in
$E$. The orbit map therefore extends to $E$. Testing on
$\varphi\in C_c^\infty(0,\infty)$ identifies its extension with the
stated kernel, since $Ce^{-tC}$ is uniformly bounded on the support of
$\varphi$. For real $X$ we apply the complex result to the complexified
couple and compare Gaussian norms on a real orthonormal basis.
\end{proof}

\medskip\noindent
\textit{The Gaussian orbit space.}
Let $X$ have type two and let $-C$ generate an exponentially stable
analytic semigroup, with $C$ invertible and sectorial of angle less
than $\pi/2$. The map $J_C$ with domain $G_C$ is closed from $X$ to
$\gamma(L^2(\R_+);X)$. Indeed, convergence in $X$ identifies any
limit of the operators on test functions supported away from zero.
Thus $G_C$ is Banach and has type two, since its graph is a closed
subspace of $X\oplus\gamma(L^2(\R_+);X)$ and the Gaussian series
realizes the second summand in an $X$-valued $L^2$ space.

The graph norm is equivalent to $\|J_Cx\|_\gamma$. To see this,
integrate first on $(\varepsilon,L)$ and let $\varepsilon\downarrow0$.
This gives
\[
 J_Cx\,\mathbf1_{(0,L)}=(I-S_C(L))x .
\]
Choose $L$ with $\|S_C(L)\|<1$ and use
$\|J_Cx\|_{\mathcal L(L^2,X)}\leq\|J_Cx\|_\gamma$.
By type two, $L^2(\R_+;X)\hookrightarrow\gamma(L^2(\R_+);X)$, so
the semigroup characterization of real interpolation in
\eqref{p2:endpoint-orbit-norm} gives
$D(C)\hookrightarrow R\hookrightarrow G_C$. In fact $D(C)$ is dense
in $G_C$. Indeed, $S_C(\varepsilon)x\in D(C)$ for $\varepsilon>0$ and
\[
 J_CS_C(\varepsilon)x=S_C(\varepsilon)J_Cx\longrightarrow J_Cx
 \quad\text{in }\gamma(L^2(\R_+);X)
\]
by finite-rank approximation. For complex $X$ under the hypotheses of
Proposition~\ref{p2ao:automatic}, this also identifies $G_C$ with
$H^\gamma_{1/2,C}$ up to equivalent norms. Indeed, the two norms are
equivalent on $D(C^2)$ by the computation above, and the same
smoothing argument gives density of this core in $G_C$.

If $C'=C+aI$ has the same stability and analyticity properties, then
on $(0,1)$ we have
\[
 J_{C'}x(r)=e^{-ar}\big(J_Cx(r)+aS_C(r)x\big).
\]
Multiplication by $e^{-ar}$ is bounded on $L^2(0,1)$, and the extra
term before multiplication has Bochner $L^2$ norm bounded by a constant
times $\|x\|_X$. Both tails on $(1,\infty)$ satisfy the same bound by
analyticity and exponential decay. The ideal property and the reverse
shift give $G_{C'}=G_C$ with equivalent norms.

\subsection{The square function on scalar \texorpdfstring{$L^q$}{Lq} spaces}

For this subsection let $X=L^q(\mathcal O,\mu)$ with $2<q<\infty$ and
$\mu$ $\sigma$-finite. We allow \emph{any} continuously embedded Banach
space $F\hookrightarrow X$. Suppose $A$ is densely defined and sectorial
of angle less than $\pi/2$, and write $S_A(t)=e^{-tA}$. For
$f\in L^q(0,T;X)$ and $\varepsilon>0$ set
\[
 (\mathcal Q_{A,\varepsilon}f)(t,\xi)
 =\left(\int_0^{(t-\varepsilon)_+}
       |AS_A(t-s)f(s)(\xi)|^2\,\mathrm ds\right)^{1/2},
 \quad
 \mathcal Q_A f=\lim_{\varepsilon\downarrow0}\mathcal Q_{A,\varepsilon}f .
\]
The limit is increasing and may be infinite. Indeed, on each strip
$t-s\geq\varepsilon$ the operator $AS_A(t-s)$ is bounded and
norm-continuous. The Bochner $L^q$ identification gives jointly
measurable representatives that agree almost everywhere on overlaps.
Minkowski's inequality in $L^{q/2}(\mathcal O)$ and Young's inequality
in time bound each truncated square function from $L^q(0,T;X)$ to
$L^q((0,T)\times\mathcal O)$.

\begin{proposition}\label{p2:deterministic-reduction}
Fix $0<T<\infty$ and $U\ne\{0\}$. Under the above assumptions the
following estimates are equivalent, with best constants comparable up
to factors depending only on $q$ and $X$.
\begin{enumerate}
\item For every progressively measurable
$g\in L^q(\Omega\times(0,T);\gamma(U,F))$, the mild convolution takes
values in $D(A)$ almost everywhere and satisfies
\begin{equation}\label{p2:stoch-spatial}
 \left\|A\int_0^\cdot S_A(\cdot-s)g(s)\,\mathrm dW_s\right\|
       _{L^q(\Omega\times(0,T);X)}
 \leq c\|g\|_{L^q(\Omega\times(0,T);\gamma(U,F))}.
\end{equation}
\item For every $f\in L^q(0,T;F)$,
\begin{equation}\label{p2:det-square}
 \|\mathcal Q_A f\|_{L^q((0,T)\times\mathcal O)}
 \leq c'\|f\|_{L^q(0,T;F)}.
\end{equation}
\end{enumerate}
\end{proposition}

\begin{proof}
Assume \eqref{p2:stoch-spatial}. For a unit vector $e\in U$ take
$g(s)h=\langle h,e\rangle_U f(s)$, so $\|g(s)\|_{\gamma(U,F)}=\|f(s)\|_F$.
Let $u$ be the mild convolution and $\beta(t)=W(t)e$. For
$J_n=(I+A/n)^{-1}$, the bounded operator $AJ_n$ commutes with $S_A$.
Consequently, for almost every $t$,
\[
 J_nAu(t)=\int_0^t AS_A(t-s)J_nf(s)\,\mathrm d\beta_s .
\]
The It\^o isomorphism and
$\gamma(L^2(0,t);X)\simeq L^q(\mathcal O;L^2(0,t))$ give
\[
 \|\mathcal Q_{A,\varepsilon}(J_nf)\|_{L^q}
 \leq\|\mathcal Q_A(J_nf)\|_{L^q}
 \lesssim_{q,X}\|J_nAu\|_{L^q(\Omega\times(0,T);X)}.
\]
As $n\to\infty$, $J_nf\to f$ in $L^q(0,T;X)$ and $J_nAu\to Au$ in
$L^q(\Omega\times(0,T);X)$. The reverse triangle inequality and the
truncated bound allow passage to the limit on the left. Monotone
convergence as $\varepsilon\downarrow0$ proves \eqref{p2:det-square}.
This argument requires no invariance of $F$ under $J_n$.

For the converse we record how to reduce to separable noise. A strongly
measurable $\gamma(U,F)$-valued process $g$ takes values almost
everywhere in a separable subspace. Approximate a countable dense set
there by finite-rank operators and let $U_0$ be the closed span of all
their Hilbert space coordinates. By the ideal property,
$g=gP_{U_0}$ almost everywhere and
$\|g|_{U_0}\|_{\gamma(U_0,F)}=\|g\|_{\gamma(U,F)}$.
Restriction preserves progressiveness, and left composition by a
bounded operator preserves this support. Integration against $W$ then
agrees with integration against $W|_{U_0}$, first for elementary inputs
and then by approximation in the stochastic integral norm. Comparing
two supports in their closed linear span shows independence of the
choice. This argument applies to any input space and to zero extensions
after stopping times.

Let $\mathcal K(t,s)=AS_A(t-s)$ for $s<t$, with $\mathcal K=0$
otherwise. By $\gamma$-Fubini, \eqref{p2:det-square} is equivalent,
up to constants, to boundedness of
\[
 f\longmapsto [t\mapsto \mathcal K(t,\cdot)f(\cdot)]
 \quad\text{from }L^q(0,T;F)
 \text{ to } L^q(0,T;\gamma(L^2(0,T);X)).
\]
Indeed, the $L^q(\mathcal O;L^2(0,T))$ representative restricts on
each strip to the truncated kernel. Since the \emph{target} $X$ has
type two, \cite{LV21}*{Proposition~3.5} lifts this estimate to inputs
in $\gamma(U_0,F)$ with input-time space $L^2(0,T;U_0)$, uniformly in $U_0$.
Applying the estimate pathwise and using the It\^o isomorphism in the
UMD space $X$ \cite{LV21}*{Proposition~3.4} gives
\[
 v(t)=\int_0^t AS_A(t-s)g(s)\,\mathrm dW_s,\quad
 \|v\|_{L^q(\Omega\times(0,T);X)}
 \lesssim_{q,X} c'\|g\|_{L^q(\Omega\times(0,T);\gamma(U,F))}.
\]

It remains to identify $v$ with $Au$. Denote truncation to
$s<(t-\varepsilon)_+$ by a subscript $\varepsilon$. For almost every
$(\omega,t)$, the omitted integrand is represented by
$\mathcal R_{\omega,t}P_{\varepsilon,t}$, where $\mathcal R_{\omega,t}$
is the full Gaussian operator and $P_{\varepsilon,t}$ is multiplication
by $1_{((t-\varepsilon)_+,t)}$ on $L^2(0,T;U_0)$. These orthogonal
projections converge strongly to zero. Finite-rank approximation thus
gives $\|\mathcal R_{\omega,t}P_{\varepsilon,t}\|_\gamma\to0$, with
majorant $\|\mathcal R_{\omega,t}\|_\gamma$ in $L^q$. Dominated
convergence and the It\^o isomorphism yield $v_\varepsilon\to v$ in
$L^q(\Omega\times(0,T);X)$. The corresponding convergence
$u_\varepsilon\to u$ follows from boundedness of $S_A$ on $[0,T]$
and the martingale type two estimate \cite{AV25}*{Proposition~2.4},
since
\[
 \|u-u_\varepsilon\|_{L^q(\Omega\times(0,T);X)}^2
 \lesssim
 \big\|1_{(0,\varepsilon)}*\|g\|_{\gamma(U,F)}^2\big\|_{L^{q/2}(\Omega\times(0,T))}
 \leq \varepsilon\|g\|_{L^q(\Omega\times(0,T);\gamma(U,F))}^2 .
\]
For $C=A+\omega$ with $\omega>0$, moving $C^{-1}$ inside the
truncated integral gives $u_\varepsilon=C^{-1}(v_\varepsilon+\omega
u_\varepsilon)$. Passing to the limit yields $u=C^{-1}(v+\omega u)$
almost everywhere, as required.
\end{proof}

\begin{proposition}\label{p2:necessary-orbit}
Under the hypotheses of Proposition~\ref{p2:deterministic-reduction},
if \eqref{p2:stoch-spatial} holds on $(0,2)$, then
\begin{equation}\label{p2:orbit}
 \left\|\left(\int_0^1|AS_A(s)x|^2\,\mathrm ds\right)^{1/2}
                  \right\|_{L^q(\mathcal O)}
 \leq C_0\|x\|_F,\quad x\in F.
\end{equation}
\end{proposition}

\begin{proof}
Take $f(s)=x$ on $(0,2)$ in \eqref{p2:det-square}, as in
\cite{LV21}*{Proposition~3.8 and Remark~3.9}. For $1<t<2$ the square
of $\mathcal Q_A f(t)$ dominates $\int_0^1|AS_A(s)x|^2\,\mathrm ds$.
Integrating over $(1,2)$ proves \eqref{p2:orbit} with $C_0=2^{1/q}c'$.
\end{proof}

In particular, if $F=E=[X,D(A)]_{1/2}$ and $U\ne\{0\}$, unweighted
spatial stochastic maximal regularity at any $p>2$ permits this test at
$p=q$ by \cite{AV25}*{Theorem~3.12}. For zero noise the orbit bound
for an invertible $R$-sectorial shift follows directly from
Proposition~\ref{p2ao:automatic}.

\subsection{Dyadic averaging}\label{sec:dyadic-sampling}

We return to general Banach spaces. For $j\geq1$ put $\delta_j=2^{-j}$
and $I_j=(\delta_j,2\delta_j)$. On finitely supported sequences
$v=(v_j)_j$ of $Y$-valued functions on $\R$ define
\begin{equation}\label{t3:averager}
 (\mathcal Av)(t,r)=\sum_{j\geq1}\delta_j^{-1/2}1_{I_j}(r)v_j(t-r).
\end{equation}
Disjointness of the lag intervals eliminates the random signs in the
output of the $R$-bound. For Theorem~\ref{p2r:main} we use the
implication from $(S_{p_0})$ to \eqref{p2:dyadic-average}. The
converse and the scalar estimate in Step~3 give $(S_q)$ on $L^q$.

\begin{lemma}\label{p2:dyadic-averaging}
Let $Y$ be a UMD space of type two and $2<p_0<\infty$. Then $Y$
satisfies $(S_{p_0})$ if and only if
\begin{equation}\label{p2:dyadic-average}
 \|\mathcal Av\|_{L^{p_0}(\R;\gamma(L^2(0,1);Y))}
 \lesssim\|(v_j)_j\|_{L^{p_0}(\R;\gamma(\ell^2;Y))}
\end{equation}
for every finitely supported sequence of strongly measurable functions
with finite right-hand side. In particular, \eqref{p2:dyadic-average}
holds for $Y=L^q(\mathcal O,\mu)$ on any measure space when $p_0=q>2$.
\end{lemma}

\begin{proof}
Write $\mathcal V=L^{p_0}(\R;Y)$, $\mathcal G=L^{p_0}(\R;\gamma(L^2(\R_+);Y))$, and
\[
 (N_av)(t)=[r\mapsto a(r)v(t-r)],\quad a\in L^2(\R_+).
\]
Type two and Young's inequality at $p_0/2$ give
$\|N_a\|_{\mathcal L(\mathcal V,\mathcal G)}\lesssim_Y\|a\|_2$, since the squared Bochner
$L^2$ norm in $r$ is $(|a|^2*\|v\|_Y^2)(t)$, with $a$ extended by zero.

\textit{Step~1. Reduction to the annuli $I_j$.}
By \cite{LVVW26}*{Lemma~4.2}, $(S_{p_0})$ is equivalent to
$R$-boundedness of the family $N_{h_d}$, $d>0$, on the half-line
with inputs extended by zero. Indeed, the It\^o isomorphism applies
to each signed sum of integrals, and the change of variables $r=t-s$
preserves its Gaussian norm. The deterministic estimate applies
pathwise to random inputs, and the converse follows by testing on
deterministic inputs. The bound on $\R$ implies the half-line bound
by restriction. Conversely, translate a finite family of compactly
supported inputs into $\R_+$. The outputs vanish for $t<0$ by
causality, so density gives the bound on $\R$.

Put $a_j=\delta_j^{-1/2}1_{I_j}$. Multiplication by a sign
$\varepsilon_j$ on each $I_j$ is unitary on $L^2(0,1)$. Hence
\[
 \Big\|\sum_j\varepsilon_j N_{a_j}v_j\Big\|_{\mathcal G}
 =\|\mathcal Av\|_{L^{p_0}(\R;\gamma(L^2(0,1);Y))}.
\]
By Kahane's inequality, Fubini and finite cotype of $Y$,
$(\mathbb E_\varepsilon\|\sum_j\varepsilon_jv_j\|_{\mathcal V}^2)^{1/2}$ is
equivalent to the right-hand side of \eqref{p2:dyadic-average}.
Thus \eqref{p2:dyadic-average} is equivalent to the $R$-bound for
$N_{a_j}$ at distinct scales. The same bound allows repeated scales.
For a list $(j_i)$, apply the distinct-scale bound with signs
$\sigma_j$ to $w_j=\sum_{i:j_i=j}\eta_i v_i$ and average over
independent signs $\eta_i$. For fixed $(\sigma_j)$ the products
$\sigma_{j_i}\eta_i$ are independent signs.

Since $a_j=\sqrt2\,h_{2\delta_j}-h_{\delta_j}$, this proves the forward
implication. Conversely, the identities
\[
 h_{2^{-k}}=\sum_{m\geq1}2^{-m/2}a_{k+m},\quad k\geq0,
\]
give an $R$-bound for all $N_{h_{2^{-k}}}$, $k\geq0$, by summability
and continuity of $a\mapsto N_a$.

\textit{Step~2. Passage to arbitrary lengths.}
We use the diagonal multiplier argument of
\cite{LVVW26}*{Proposition~4.7} in the special case of interval kernels.
For $0<d_i\leq1$, $1\leq i\leq n$, take dyadic $b_i$ with
$d_i\leq b_i<2d_i$ and $b_i\leq1$. Let $Z_n$ be the space of sums
$\sum_i\varepsilon_i y_i$ in $L^2(\Omega_\varepsilon;Y)$ and set
\[
 M(r)\Big(\sum_i\varepsilon_i y_i\Big)
 =\sum_i\varepsilon_i\sqrt{b_i/d_i}\,1_{\{r<d_i\}}y_i .
\]
The family $\{M(r):r>0\}$ is $R$-bounded on $Z_n$ uniformly in the
lengths and in $n$. To see this, first remove the factors
$\sqrt{b_i/d_i}\leq\sqrt2$ by contraction. Given finitely many $r_\ell$,
consider the double sum $\sum_{\ell,i}\eta_\ell\varepsilon_i y_{\ell i}$
with independent signs. Reveal $\eta_\ell$ at time $r_\ell$ and
$\varepsilon_i$ at time $d_i$, one sign at a time, revealing the
$\varepsilon_i$ first in case of ties. The conditional expectation
of the sum contains exactly the terms with both signs revealed.
Retaining the martingale differences at the $\varepsilon_i$ steps
therefore selects precisely the terms $r_\ell<d_i$. This projection
is the average of the identity and the martingale transform that
changes signs at the $\eta_\ell$ steps. The UMD inequality at exponent
two gives the required uniform bound.

For $c=b,d$ put
$\Phi_c(t,r)=\sum_i\varepsilon_i h_{c_i}(r)v_i(t-r)$.
These kernels belong to $L^2(\R_+;Z_n)$ for almost every $t$ by the
Bochner estimate above. The space $Z_n$ inherits type two, and $M$
has bounded step-function orbits supported in $(0,1)$. Since
$\Phi_d=M\Phi_b$, the $\gamma$-multiplier theorem
\cite{NVW15G}*{Proposition~2.3} gives
\begin{align*}
 \left(\mathbb E_\varepsilon
        \Big\|\sum_i\varepsilon_i N_{h_{d_i}}v_i\Big\|_{\mathcal G}^2\right)^{1/2}
 &\simeq_{p_0}\|\Phi_d\|_{L^{p_0}(\R;\gamma(L^2(\R_+);Z_n))}\\
 &\lesssim\|\Phi_b\|_{L^{p_0}(\R;\gamma(L^2(\R_+);Z_n))}.
\end{align*}
Here the equivalence follows by Fubini in the Gaussian and sign
variables and Kahane's inequality in the signs. Applying it also to
$\Phi_b$ gives the bound for all lengths at most one.

To remove this restriction, let
$U_\lambda v(t)=\lambda^{1/p_0}v(\lambda t)$ on $\mathcal V$ and
$V_\lambda\varphi(r)=\lambda^{1/2}\varphi(\lambda r)$ on $L^2(\R_+)$.
For $a_\lambda(r)=\lambda^{1/2}a(\lambda r)$, substitution in the
lag integral gives
\[
 (N_{a_\lambda}U_\lambda v)(t)
    =\lambda^{1/p_0}(N_av)(\lambda t)\circ V_\lambda^{-1}.
\]
Both changes of scale are isometric. Taking a common
$\lambda=\max(1,\max_i d_i)$ sends each $h_{d_i}$ to
$h_{d_i/\lambda}$, which gives the full $R$-bound.

\textit{Step~3. Scalar $L^q$ spaces.}
For $\sigma$-finite $\mu$, the Gaussian square-function identification
reduces the square of \eqref{p2:dyadic-average} at $p_0=q$ to
\[
 \Big\|\sum_j\delta_j^{-1}\int_{I_j}|v_j(t-r,\xi)|^2\,\mathrm dr
 \Big\|_{L^{q/2}(\R\times\mathcal O)}
 \lesssim_q\Big\|\sum_j|v_j|^2\Big\|_{L^{q/2}(\R\times\mathcal O)}.
\]
Pair the left-hand sum with a nonnegative function $\Xi$ in the dual
space and shift $t$ by $r$. The average of $\Xi$ on $t+I_j$ is at most
twice its forward maximal function in time. The scalar maximal
inequality at exponent $(q/2)'>1$ and duality prove the estimate.

For general $\mu$, every $x\in L^q(\mathcal O,\mu)$ vanishes off the
$\sigma$-finite union of the sets $\{|x|>1/m\}$. A finite family of
strongly measurable $L^q$-valued functions thus takes values almost
everywhere in $L^q(S,\mu|_S)$ for a common $\sigma$-finite $S$, by
taking the union for the countably many values of simple approximants.
Restriction commutes with conditional expectation and zero extension
is isometric, also on Gaussian operator spaces. This gives the UMD and
type two bounds by reduction to $S$, and transfers the estimate just
proved to the original space.
\end{proof}

For real $Y$, the bound \eqref{p2:dyadic-average} passes to the
complexification by taking real and imaginary parts of the columns
and using the Gaussian norm comparison in
Subsection~\ref{p2r:known-orbit}.

\subsection{Sampling the orbit and recovering the kernel}

We will use the next lemma for $CS_C(r)$ and, in
Section~\ref{sec:temporal}, for $r^{-\theta}S_C(r)$. The deterministic
estimate \eqref{p2:kernel-transfer} allows any Banach input space.
Only the target must have type two and satisfy the averaging bound.
For the weighted stochastic estimate \eqref{p2:weighted-transfer}
we also use type two of the input, the UMD property of the target
and a derivative bound on the kernel.

\begin{lemma}\label{p2:sampling}
Let $F$ be a Banach space and let $Y$ have type two and satisfy
\eqref{p2:dyadic-average} at some $p_0>2$. Let $S$ be a strongly
continuous semigroup on $Y$ such that $\{S(h):0\leq h\leq1\}$ is
$\gamma$-bounded. Suppose that
$k\colon(0,\infty)\to\mathcal L(F,Y)$ is norm-continuous,
$\int_1^\infty\|k(r)\|_{\mathcal L(F,Y)}^2\,\mathrm dr<\infty$, and, for
some $\theta\geq0$,
\begin{equation}\label{p2:sample-identity}
 k(r+h)=\left(\frac{r}{r+h}\right)^\theta S(h)k(r),
 \quad r>0,\quad 0\leq h\leq1.
\end{equation}
If $\|k(\cdot)x\|_{\gamma(L^2(0,1);Y)}\leq K\|x\|_F$ for every $x\in F$,
then for every $f\in L^{p_0}(\R;F)$,
\begin{equation}\label{p2:kernel-transfer}
 \|t\mapsto[r\mapsto k(r)f(t-r)]\|_{L^{p_0}(\R;\gamma(L^2(\R_+);Y))}
 \lesssim\|f\|_{L^{p_0}(\R;F)} .
\end{equation}
Equivalently, the estimate holds in the variable $s=t-r$ for the
causal kernel $\mathcal K(t,s)=1_{\{s<t\}}k(t-s)$, with $k$ extended
by zero. Under these same hypotheses,
$\|k(r)\|_{\mathcal L(F,Y)}\lesssim r^{-1/2}$ for $0<r\leq1$.

Assume further that $F$ has type two, $Y$ is UMD, and $k$ is
continuously differentiable on $(0,\infty)$ with
\[
 \|k(r)\|_{\mathcal L(F,Y)}+r\|k'(r)\|_{\mathcal L(F,Y)}
       \lesssim r^{-1/2},\quad r>0 .
\]
For $2<p<\infty$, $-1<\kappa<p/2-1$ and $w(t)=t^\kappa$, every
progressively measurable $g$ with finite right-hand side satisfies
\begin{equation}\label{p2:weighted-transfer}
 \left\|\int_0^\cdot k(\cdot-s)g(s)\,\mathrm dW_s\right\|_{L^p(\Omega\times\R_+,w;Y)}
 \lesssim \|g\|_{L^p(\Omega\times\R_+,w;\gamma(U,F))}.
\end{equation}
The constant is independent of the stochastic basis and of $U$.
\end{lemma}

\begin{proof}
\textit{Step~1. Sampling at earlier lags.}
For each $j$ put
\[
 \tau_j=\delta_j/2,\quad J_j=(\delta_j/4,\tau_j),\quad
 T_j=\sqrt{\delta_j}\,k(\tau_j).
\]
For $r\in J_j$, the first use of \eqref{p2:sample-identity} gives
\[
 (r/\tau_j)^\theta S(\tau_j-r)k(r)x=k(\tau_j)x .
\]
The multipliers on the disjoint $J_j$ have a common $\gamma$-bound by
scalar contraction, and their orbits are strongly measurable and bounded
on a set of finite measure. Type two places those orbits in the required
Gaussian space. Apply the $\gamma$-multiplier theorem
\cite{NVW15G}*{Proposition~2.3} to $k(\cdot)x$ on $\bigcup_jJ_j$.
Precomposition with the isometry $e_j\mapsto2\delta_j^{-1/2}1_{J_j}$
gives the columns $T_jx/2$, hence
\[
 \|(T_jx)_j\|_{\gamma(\ell^2;Y)}\lesssim K\|x\|_F.
\]
Thus $t\mapsto(T_jf(t))_j$ belongs to
$L^{p_0}(\R;\gamma(\ell^2;Y))$.

\textit{Step~2. Reconstruction on the dyadic intervals.}
For $r\in I_j$ we now apply \eqref{p2:sample-identity} forward from
$\tau_j$ to $r$. This gives
\[
 k(r)f(t-r)
   =(\tau_j/r)^\theta S(r-\tau_j)\,
        \delta_j^{-1/2}T_j f(t-r).
\]
The last factor is exactly \eqref{t3:averager} on $I_j$ with
$v_j=T_j f$. The preceding multipliers are again $\gamma$-bounded
with bounded, strongly measurable orbits. If $\mathcal T_N f$ is the
kernel restricted to the first $N$ intervals and zero elsewhere, then
for $M>N\geq0$ the multiplier theorem and \eqref{p2:dyadic-average} yield
\[
 \|\mathcal T_M f-\mathcal T_N f\|_{L^{p_0}(\R;\gamma(L^2(0,1);Y))}
 \lesssim\|t\mapsto(T_jf(t))_{N<j\leq M}\|_{L^{p_0}(\R;\gamma(\ell^2;Y))}.
\]
Each finite sum is strongly measurable by the Bochner estimate used
in Lemma~\ref{p2:dyadic-averaging} and type two. The right-hand side
tends to zero by finite-rank density and domination by $CK\|f(t)\|_F$.
Taking one column at a time in Step~1 gives $\sup_j\|T_j\|<\infty$.
The reconstruction formula therefore yields
$\|k(r)\|_{\mathcal L(F,Y)}\lesssim r^{-1/2}$ for $0<r\leq1$,
using norm continuity at the dyadic endpoints.
Since $p_0'=p_0/(p_0-1)<2$, H\"older's inequality gives Bochner
integrability of $r\mapsto k(r)f(t-r)$ on $(0,1)$. On each
$(2^{-m},1)$ the limit agrees with $\mathcal T_m f$ for almost
every $t$. Testing first on bounded functions supported away from
zero and then passing to the limit identifies the kernel on $(0,1)$.

For $r\geq1$ the squared Bochner $L^2$ norm in lag is bounded by
$(1_{[1,\infty)}\|k\|^2)*\|f\|_F^2$. Young's inequality at $p_0/2$
and type two give the remaining part of \eqref{p2:kernel-transfer}.
After zero extension to $L^2(\R)$ the substitution $r=t-s$ acts
by a unitary. Strong continuity of these unitaries and their adjoints
in $t$, together with finite-rank approximation, gives strong
measurability in the input-time formulation.

\textit{Step~3. Weighted stochastic estimates.}
The derivative bound makes $\mathcal K$ a $(1,2)$-standard kernel
by \cite{LV21}*{Lemma~4.3}. Indeed, perturbing either variable by
$|h|\leq|t-s|/2$ preserves the sign of the lag and changes the kernel
by at most $C|h||t-s|^{-3/2}$. This gives the square-Dini condition
with linear modulus. The strong estimate \eqref{p2:kernel-transfer}
implies the weak $L^{p_0}$ bound required by
\cite{LV21}*{Theorem~6.3(i)}. Since both $F$ and $Y$ have type two and
$|t|^\kappa\in A_{p/2}(\R)$, that theorem gives the Gaussian kernel
estimate on weighted $L^p(\R;F)$. Zero extension of inputs gives the
corresponding half-line estimate.

The passage to \eqref{p2:weighted-transfer} is the one used in
Proposition~\ref{p2:deterministic-reduction}. Restrict to a separable
noise support, lift the deterministic estimate to $\gamma(U,F)$ by
type two of $Y$, and apply the It\^o isomorphism in $Y$
\cite{LV21}*{Propositions~3.4--3.5}. To identify the stochastic integral,
first truncate to $s<(t-\varepsilon)_+$. The kernel is then bounded
on bounded time intervals, and $w^{-2/(p-2)}$ is integrable near zero,
so H\"older's inequality gives the required local $L^2$ integrability
of $g$. As $\varepsilon\downarrow0$, the projection argument in
Proposition~\ref{p2:deterministic-reduction} gives convergence in
Gaussian norm almost everywhere. The lifted bound and dominated
convergence yield convergence in the weighted $L^p$ space in
\eqref{p2:weighted-transfer}.
\end{proof}

For scalar $X=L^q(\mathcal O,\mu)$ write
$\|\Phi\|_{X(L^2(J))}=\|\xi\mapsto\|\Phi(\cdot,\xi)\|_{L^2(J)}\|_X$.
We can now reverse the constant-input test in
Proposition~\ref{p2:necessary-orbit}.

\begin{proposition}\label{p2:static-theorem}
Let $2<q<\infty$, let $\mu$ be $\sigma$-finite, and let
$F\hookrightarrow X=L^q(\mathcal O,\mu)$ be a Banach space. Let $C$ be densely defined and invertible. Suppose
that $-C$ generates an exponentially stable analytic semigroup $S_C$
on $X$ and that $\{S_C(t):0\leq t\leq1\}$ is $R$-bounded.
The following are equivalent.
\begin{enumerate}
\item There is $K<\infty$ such that, for every $x\in F$,
\[
 \|s\mapsto CS_C(s)x\|_{X(L^2(0,1))}\leq K\|x\|_F .
\]
\item For every $T>0$ there is $L_T<\infty$ such that, for every
$f\in L^q(0,T;F)$,
\begin{equation}\label{p2:static-det-result}
 \left\|\left(\int_0^t|CS_C(t-s)f(s)|^2\,\mathrm ds\right)^{1/2}
                          \right\|_{L^q((0,T)\times\mathcal O)}
       \leq L_T\|f\|_{L^q(0,T;F)} .
\end{equation}
\item For every $T>0$ there is $L'_T<\infty$ such that, for every
cylindrical Brownian motion $W$ on any real Hilbert space $U$ and every
progressively measurable $g\in L^q(\Omega\times(0,T);\gamma(U,F))$,
the mild convolution belongs to $D(C)$ almost everywhere and
\begin{equation}\label{p2:static-stoch-result}
 \left\|C\int_0^\cdot S_C(\cdot-s)g(s)\,\mathrm dW_s\right\|
                    _{L^q(\Omega\times(0,T);X)}
       \leq L'_T\|g\|_{L^q(\Omega\times(0,T);\gamma(U,F))}.
\end{equation}
\end{enumerate}
The constants in (2) and (3) may be chosen independently of $T$.
It suffices to assume (2) on $(0,2)$.
\end{proposition}

\begin{proof}
By the Gaussian square-function identification, (1) is the orbit
hypothesis of Lemma~\ref{p2:sampling} for $k(r)=CS_C(r)$. The
semigroup law gives \eqref{p2:sample-identity} with $\theta=0$, and
the semigroup is $\gamma$-bounded on $[0,1]$. Analyticity gives norm
continuity at positive lags. For $r\geq1$, the factorization
$CS_C(r)=CS_C(1/2)S_C(r-1/2)$ gives a square-integrable tail. Apply
Lemma~\ref{p2:dyadic-averaging} with $p_0=q$ and then
\eqref{p2:kernel-transfer} to $f$ extended by zero. This proves \eqref{p2:static-det-result}
with a constant independent of $T$. The test in
Proposition~\ref{p2:necessary-orbit} recovers (1) from (2) at $T=2$.

Since $C$ is sectorial of angle less than $\pi/2$,
Proposition~\ref{p2:deterministic-reduction} gives (3) from (2)
uniformly in $T$ for $U\ne\{0\}$. Only the target $X$ needs type two
in this step. The case $U=\{0\}$ is immediate, and (3) for $U=\R$
already implies (2).
\end{proof}

For mixed norms the orbit bound alone need not imply the convolution
estimate (Example~\ref{ex:mixed-norm}).

\subsection{Weighted spatial regularity on stopped intervals}

\begin{proposition}\label{p2:full-spatial-criterion}
Let $X$ be a UMD space of type two satisfying \eqref{p2:dyadic-average}
for some $p_0>2$. Suppose that $C$ is densely defined, invertible and
$R$-sectorial of angle less than $\pi/2$, with exponentially stable
semigroup $S_C(t)=e^{-tC}$. For every real Hilbert noise space $U$,
$(C,0)\in\SMR_{p,\kappa}(G_C)$ for all $2<p<\infty$ and
$0\leq\kappa<p/2-1$.
\end{proposition}

\begin{proof}
Fix $p,\kappa$ as above and $T>0$. Put $G=G_C$. By
Subsection~\ref{p2r:known-orbit}, $G$ has type two and $D(C)$ is
dense in $G$.
By \cite{KW04}*{Theorem~1.11}, $S_C$ is
$R$-bounded on $[0,1]$ and $C$ has deterministic maximal
$L^p$-regularity.

\textit{Step~1. The estimate for smooth data.}
The kernel $k(r)=CS_C(r)\colon G\to X$ is norm differentiable for
$r>0$, has an exponentially decaying tail and satisfies
\eqref{p2:sample-identity} with $\theta=0$. The orbit bound holds
by definition of $G$. The first part of Lemma~\ref{p2:sampling}
therefore gives $\|k(r)\|_{G\to X}\lesssim r^{-1/2}$ near zero,
hence for all $r>0$. Since
\[
 k'(r)=-CS_C(r/2)k(r/2),\quad
 \|CS_C(r/2)\|_{X\to X}\lesssim r^{-1},
\]
the derivative bound in the second part of the lemma follows as well.

Take adapted step inputs $f,g$ with finitely many values in $D(C)$
and in the finite-rank operators from $U$ to $D(C)$, respectively.
Both mild convolutions can be taken in $D(C)$, so $C$ passes inside
the integrals. For their sum $z$, \eqref{p2:weighted-transfer} applied
to $g$ extended by zero and weighted deterministic maximal regularity
\cite{AV25}*{Theorem~3.4} applied pathwise give
\[
 \|Cz\|_{p,\kappa;X}^{0,T}\leq N_T D_{p,\kappa}^{0,T}(f,g;G).
\]
For $y\in D(C)$, $\int_0^h CS_C(r)y\,\mathrm dr=(I-S_C(h))y$.
Since $CS_C(r)$ is uniformly bounded from $D(C)$ to $X$ on $(0,T)$,
deterministic and stochastic Fubini give
\[
 z(t)+\int_0^t Cz(s)\,\mathrm ds=\int_0^t f(s)\,\mathrm ds+\int_0^t g(s)\,\mathrm dW_s .
\]
This identity supplies a continuous adapted version of $z$.

\textit{Step~2. Passage to general inputs.}
First cut off the data on $(0,\varepsilon)$, so they belong to
unweighted $L^p$. After zero extension, average over the preceding
mesh interval on each cell of a uniform partition. This gives adapted
step processes converging in unweighted $L^p$ by continuity of
translations, hence also in the weighted norm since $t^\kappa\leq
T^\kappa$. Approximate the coefficients by finite-valued ones using
density of $D(C)$ in $X$ and $G$ and finite-rank density in
$\gamma(U,G)$. Letting $\varepsilon\downarrow0$ gives approximations
$f_n,g_n$ of the original inputs.

The bound in Step~1 and boundedness of $C^{-1}\colon X\to D(C)$ make
the corresponding solutions $z_n$ Cauchy in
$L^p(\Omega;L^p(0,T,w_\kappa^0;D(C)))$.
The embedding $L^p(0,T,t^\kappa)\hookrightarrow L^2(0,T)$ follows
from $\kappa<p/2-1$. Thus the time integrals in the strong equations
converge in $L^p(\Omega;\mathcal C([0,T];X))$, and the stochastic
integrals converge there by \cite{AV25}*{Proposition~2.4}. The
continuous adapted limit agrees almost everywhere with the
$D(C)$-valued limit. It belongs to $L^2(0,T;D(C))$ almost surely and
satisfies the strong equation simultaneously for all $t$ outside
one null set. At each fixed $t$, boundedness of $S_C$ and the same
integral estimate give convergence of the mild formulas in
$L^p(\Omega;X)$, identifying the limit with the mild solution.

\textit{Step~3. Localization.}
For a deterministic $a\in[0,T]$ and a stopping time $\tau\in[a,T]$,
translate the inputs by $a$ and extend them by zero after $\tau-a$ up
to the fixed horizon $T$. With filtration $(\mathcal F_{a+r})_{r\geq0}$
the driving noise is $W(a+r)-W(a)$, and $w^a_\kappa(a+r)=r^\kappa$.
Restricting the strong equation to $[0,\tau-a]$ and using the stopping
property of the stochastic integral gives the required solution.
The fixed-horizon estimate bounds its norm on the shorter interval,
with the same input norms and a constant independent of $a$ and $\tau$.
Since $\|z\|_{D(C)}\lesssim\|Cz\|_X$, this proves
\eqref{eq:smr-spatial}. The difference of two solutions solves the
homogeneous deterministic equation pathwise and hence vanishes.
\end{proof}

\section{Fractional time regularity for \texorpdfstring{$p>2$}{p > 2}}\label{sec:main-proofs}\label{sec:temporal}

\subsection{Reduction to a time estimate}\label{sec:main-proof}
The next lemma isolates the deterministic part of the argument and
the effect of an exponential change of variables. We will also use
it at the endpoint.

\begin{lemma}\label{lem:closed-operator-shift}
Let $X$ be a real or complex Banach space of martingale type two and
let $A$ be a closed, densely defined operator on $X$.
\begin{enumerate}
\item Suppose that for some $2\leq p<\infty$ and $T>0$ every
deterministic $f\in L^p(0,T;X)$ gives rise to a unique strong solution
of \eqref{eq:linear-spde} with $g=0$, and that
\[
 \|u\|_{L^p(\Omega;L^p(0,T;D(A)))}
 \leq K_T\|f\|_{L^p(0,T;X)}.
\]
Then $A$ has deterministic maximal $L^p$-regularity on $(0,T)$ and
$-A$ generates an analytic $C_0$-semigroup. If $X$ is UMD, some
positive shift of $A$ is $R$-sectorial of angle less than $\pi/2$.
\item For every $\omega>0$, replacing $A$ by $C=A+\omega I$ preserves
deterministic maximal regularity on finite intervals and all the
properties in Definitions~\ref{def:smr-spatial} and~\ref{def:smr-time},
for each fixed $F$ and, at $p=2$, each $Z$. The comparison constants
are uniform over subintervals of $[0,T]$ and stopping times bounded by $T$.
\end{enumerate}
\end{lemma}

\begin{proof}
For (1), the equation $u'=f-Au$ and the assumed estimate place $u$ in
$L^p(\Omega;W^{1,p}(0,T;X)\cap L^p(0,T;D(A)))$. Since
$A\colon D(A)\to X$ is bounded for the graph norm, $v=\E u$ satisfies
$v'+Av=f$, $v(0)=0$, and
\[
 \|v\|_{W^{1,p}(0,T;X)}+\|v\|_{L^p(0,T;D(A))}
 \lesssim (1+K_T)\|f\|_{L^p(0,T;X)}.
\]
Any deterministic solution of the homogeneous problem in this class
is a strong solution with zero data, since $p\geq2$. Thus uniqueness
also holds in the deterministic problem. Analyticity follows from
\cite{Dore93}*{Theorem~2.2}. For real $X$, these estimates pass to the
complexification by taking real and imaginary parts.

For (2), set $m_a(t)=e^{-\omega(t-a)}$. The product rule on $[a,\tau]$
shows that $u$ solves the equation for $A$ with data $(f,g)$ if and
only if $m_a u$ solves the equation for $C$ with data $(m_a f,m_a g)$.
The two graph norms on $D(C)=D(A)$ are equivalent, and so are the
induced real and complex interpolation norms. By the ideal property
this remains true for the corresponding spaces of noise coefficients.
Both $m_a$ and $m_a^{-1}$ are bounded by $e^{\omega T}$ on $[a,T]$.
This proves the assertion for the spatial and continuous-trace estimates.
The product rule also bounds multiplication by $m_a^{\pm1}$ on
$W^{1,p}(a,b,w_\kappa^a;Y)$ by $(1+\omega)e^{\omega T}$ for any
Banach space $Y$. This gives the assertion for deterministic maximal
regularity and, by interpolation with $L^p(a,b,w_\kappa^a;Y)$, for the
fractional time estimates.

To finish (1) when $X$ is UMD, choose $\omega>0$ so large that
$-(A+\omega I)$ generates an exponentially stable bounded analytic
semigroup. By (2) this shift retains maximal regularity on $(0,T)$.
The finite-interval criterion in \cite{KW04}*{Theorem~1.11 and
Remark~1.12(b)--(c)} now gives the asserted $R$-sectoriality.
\end{proof}

The stochastic convolution gains $\theta$ derivatives in time at the
expense of $\theta$ derivatives in space. To prove this on the complex
interpolation scale, we factor the convolution into a stochastic integral
with kernel $r^{-\theta}S_C(r)$ and a deterministic Volterra integral of
order $\theta$. The key point is to estimate the first factor in
$X_{1-\theta}$ with the same noise space $G_C$ as in the spatial estimate.

For the time estimate, let $X$ be a UMD space of type
two satisfying \eqref{p2:dyadic-average} for some $p_0>2$. Let $C$ be
densely defined, invertible and $R$-sectorial of angle less than
$\pi/2$, and suppose that $S_C(t)=e^{-tC}$ is exponentially stable.
Throughout the proof we use the equivalent norm $\|Cx\|_X$ on $X_1=D(C)$ and write
\[
 X_0=X,\quad X_\eta=[X_0,X_1]_\eta\quad(0<\eta<1),\quad G=G_C.
\]

\begin{proposition}\label{t3:main}
Let $(p,\kappa)$ be admissible with $p>2$, and let $T>0$ and
$0<\theta<1/2$. For a deterministic interval $[a,b]\subseteq[0,T]$
and progressively measurable data with $D_{p,\kappa}^{a,b}(f,g;G)<\infty$,
put
\[
 u_f(t)=\int_a^t S_C(t-s)f(s)\,\mathrm ds,\quad
 u_g(t)=\int_a^t S_C(t-s)g(s)\,\mathrm dW_s .
\]
Then, uniformly in $a,b$,
\begin{equation}\label{t3:target}
 \begin{aligned}
  &\|u_f\|_{L^p(\Omega;H^{\theta,p}(a,b,w_\kappa^a;X_{1-\theta}))}
   +\|u_g\|_{L^p(\Omega;H^{\theta,p}(a,b,w_\kappa^a;X_{1-\theta}))}\\
  &\quad\lesssim_{p,\kappa,\theta,T} D_{p,\kappa}^{a,b}(f,g;G).
 \end{aligned}
\end{equation}
\end{proposition}

We first deduce Theorem~\ref{p2r:main} from this proposition and
the spatial estimate of Section~\ref{sec:spatial}. The rest of this
section is devoted to the proof of Proposition~\ref{t3:main}.

\begin{proof}[Proof of Theorem~\ref{p2r:main}]
\emph{(1)$\Rightarrow$(2).}
Fix a pair $(p,\kappa)$ as in (1) and $T>0$. For deterministic
$h\in L^p(0,T/2;X)$ take $g=0$, put $f=0$ on $(0,T/2)$ and set
$f(t)=h(t-T/2)$ on $(T/2,T)$. By uniqueness on $[0,T/2]$ the
solution vanishes there. Since $t^\kappa$ is comparable to a positive
constant on $(T/2,T)$, the spatial estimate gives
\[
 \|u(T/2+\cdot)\|_{L^p(\Omega;L^p(0,T/2;D(A)))}
 \lesssim_{T,p,\kappa}\|h\|_{L^p(0,T/2;X)}.
\]
The translated process solves the problem with drift $h$ and zero
initial value for the translated filtration. Any other such solution
could be extended by zero before $T/2$, so uniqueness is preserved.
Lemma~\ref{lem:closed-operator-shift}(1) gives a positive shift
$B=A+\omega I$ of $R$-sectorial angle less than $\pi/2$. Put $C=B+\delta I$
with $\delta>0$. Then $C$ is invertible and $S_C$ is exponentially
stable, since $-\delta\in\rho(B)$ and $e^{-tB}$ is bounded.
Choose $\phi<\pi/2$ above the $R$-sectorial angle of $B$. For
$z\notin\overline{\Sigma_\phi}$ we have
$z-\delta\notin\overline{\Sigma_\phi}$ and
\[
 z(z-C)^{-1}
 =\frac{z}{z-\delta}(z-\delta)(z-\delta-B)^{-1}.
\]
As $|z-\delta|\geq\sin(\phi/2)(|z|+\delta)$, the contraction
principle gives the required $R$-bound for $C$.

It remains to prove the inclusion in (2) when $U\ne\{0\}$.
By Lemma~\ref{lem:closed-operator-shift}(2) the spatial estimate
holds for $C$ with the original space $F$. Take a unit vector $e\in U$,
write $\beta=W e$, and let $u$ solve the equation for $C$ on $[0,2]$
with $f=0$ and $g(s)h=\langle h,e\rangle x$ for $x\in F$.
Set $P_n=(I+C/n)^{-1}$ and let $Q=P_n$ or $Q=P_n-P_m$.
These operators map $X$ into $D(C)$ and commute with $C$ on $D(C)$.
Applying $Q$ to the equation and using the smooth convolution formula
from Step~1 of Proposition~\ref{p2:full-spatial-criterion} gives
\[
 QCu(t)=\int_0^t CS_C(t-s)Qx\,\mathrm d\beta_s
 \quad\text{for almost every }(\omega,t).
\]
Indeed, the two solutions for the input $Qx\in D(C)$ agree by
uniqueness for the deterministic homogeneous equation. No invariance
of $F$ under $Q$ is needed.

For $1<t<2$ restrict the deterministic integrand, in the lag variable,
to $(0,1)$. The Gaussian isometry and the ideal property give
\[
 \|J_C Qx\|_{\gamma(L^2(0,1);X)}^2
 \leq \int_1^2\E\|QCu(t)\|_X^2\,\mathrm dt .
\]
The resolvents $P_n$ are uniformly bounded and converge strongly to
$I$. Since $p>2$ and the weight is comparable to one on $(1,2)$,
the right-hand side is bounded by a constant times $\|x\|_F^2$
for $Q=P_n$ and tends to zero for $Q=P_n-P_m$ by dominated convergence.
The tail is bounded in Gaussian norm by a constant times $\|Qx\|_X$.
Thus $P_nx$ is Cauchy in $G_C$ and converges to $x$ in $X$, proving
$F\hookrightarrow G_C$.

\emph{(2)$\Rightarrow$(3).}
For the shift $C$ in (2), Lemma~\ref{p2:dyadic-averaging} supplies
\eqref{p2:dyadic-average} from $(S_{p_0})$.
Proposition~\ref{p2:full-spatial-criterion} gives existence, uniqueness
and the spatial estimate on stopped intervals for noise in $G_C$.
On deterministic intervals the solution is $u_f+u_g$, so
Proposition~\ref{t3:main} gives the time estimate. When $U\ne\{0\}$,
the ideal property embeds $\gamma(U,F)$ into $\gamma(U,G_C)$.
For $U=\{0\}$ both spaces are zero. Lemma~\ref{lem:closed-operator-shift}(2)
now transfers both estimates to $A$.
Finally, $E\hookrightarrow G_C$ follows from Proposition~\ref{p2ao:automatic}.

\emph{(3)$\Rightarrow$(1).}
The spatial estimate is part of Definition~\ref{def:smr-time}.
\end{proof}

\subsection{A Gaussian estimate for the singular orbit}\label{sec:mixed}
From now on $X$, $C$ and the interpolation scale are as in
Proposition~\ref{t3:main}.

For a separable Hilbert space $H$ and a couple $(Y_0,Y_1)$ of
$K$-convex Banach spaces, \cite{SW09}*{Theorem~2.1} gives
\begin{equation}\label{t3:gamma-interpolation}
 [\gamma(H,Y_0),\gamma(H,Y_1)]_\alpha
   =\gamma(H,[Y_0,Y_1]_\alpha),\quad 0<\alpha<1.
\end{equation}
Here and below the norms are equivalent, with the complexification
convention of Subsection~\ref{p2r:known-orbit} for real spaces.
Since $C\colon X_1\to X$ is an isometry onto $X$, both endpoints are
UMD of type two. The UMD property passes to $X_\eta$ by interpolation.
For type two, interpolate the embeddings
$L^2(0,1;X_j)\hookrightarrow\gamma(L^2(0,1);X_j)$, $j=0,1$, using
\eqref{t3:gamma-interpolation}, and test on disjoint normalized
indicators.

Write $J=(1-\partial_r^2)^{1/2}$ on $\R$. We first interpolate in the
lag variable $r$ and then use a scalar Hardy inequality to introduce
the factor $|r|^{-\theta}$.

\begin{lemma}\label{t3:mixed}
Suppose that an $X$-valued tempered distribution $v$ on $\R$ satisfies
$v\in\gamma(L^2(\R);X_1)$ and $v,v'\in\gamma(L^2(\R);X)$.
For $0<\alpha<1$,
\begin{equation}\label{t3:mixed-est}
 \|J^\alpha v\|_{\gamma(L^2;X_{1-\alpha})}
 \lesssim_\alpha \|v\|_{\gamma(L^2;X_1)}^{1-\alpha}
       \big(\|v\|_{\gamma(L^2;X)}+\|v'\|_{\gamma(L^2;X)}\big)^\alpha .
\end{equation}
\end{lemma}

\begin{proof}
We work over the complex field, using circular Gaussians.
The identity $Jv=J^{-1}v-\partial_rJ^{-1}v'$ and the ideal property
give
\[
 \|Jv\|_{\gamma(L^2;X)}
 \leq \|v\|_{\gamma(L^2;X)}+\|v'\|_{\gamma(L^2;X)},
\]
since $J^{-1}$ and $\partial_rJ^{-1}$ are contractions on $L^2$.
First assume that $\widehat v$ has compact support. Inserting a smooth
frequency cutoff equal to one near this support shows that $z\mapsto
J^zv$ is bounded and continuous on $0\leq\Re z\leq1$ and analytic
in the interior. On the boundary lines the unitarity of $J^{it}$ on
$L^2$ gives
\[
 \|J^{it}v\|_{\gamma(L^2;X_1)}=\|v\|_{\gamma(L^2;X_1)},\quad
 \|J^{1+it}v\|_{\gamma(L^2;X)}=\|Jv\|_{\gamma(L^2;X)}.
\]
Complex interpolation, using \eqref{t3:gamma-interpolation} and
$[X_1,X]_\alpha=X_{1-\alpha}$, proves \eqref{t3:mixed-est}. One may
insert $e^{\varepsilon(z-\alpha)^2}$ to ensure decay on the boundary
and then let $\varepsilon\downarrow0$.

For general $v$, let $P_n$ have symbol $\chi(\xi/n)$, where
$\chi\in C_c^\infty(\R)$ is real, even and equal to one near zero.
Since $P_n^{\mathsf t}=P_n\to I$ strongly on $L^2$, finite-rank
approximation gives $P_nv\to v$ in $\gamma(L^2;X_1)$ and
$P_nv'\to v'$ in $\gamma(L^2;X)$. Applying the estimate to
$(P_n-P_m)v$ shows that $J^\alpha P_nv$ converges in
$\gamma(L^2;X_{1-\alpha})$. Its distributional limit is $J^\alpha v$.
\end{proof}

\begin{lemma}\label{t3:hardy}
For $0<\alpha<1/2$, the operator
$\mathcal H_\alpha f=|r|^{-\alpha}J^{-\alpha}f$ is bounded on
$L^2(\R)$. It therefore acts boundedly on $\gamma(L^2(\R);Y)$ by
precomposition with its transpose for every Banach space $Y$.
\end{lemma}

\begin{proof}
For $u\ne0$, the heat kernel formula for the convolution kernel of
$J^{-\alpha}$ and the substitution $t=u^2s$ yield
\[
 0\leq G_\alpha(u)
 =c_\alpha\int_0^\infty e^{-t-u^2/(4t)}t^{(\alpha-3)/2}\,\mathrm dt
 \lesssim_\alpha |u|^{\alpha-1}.
\]
Schur's test for $|r|^{-\alpha}|r-s|^{\alpha-1}$ with weight
$|r|^{-1/2}$ reduces by scaling to the finiteness of
\[
 \int_\R |1-z|^{\alpha-1}|z|^{-1/2}\,\mathrm dz,\quad
 \int_\R |z|^{-\alpha-1/2}|z-1|^{\alpha-1}\,\mathrm dz .
\]
Both integrals converge for $0<\alpha<1/2$.
\end{proof}

We now convert the bound for $CS_C(\cdot)x$ into one for the
singular orbit $r^{-\theta}S_C(r)x$. The mixed derivative estimate
trades $\theta$ spatial derivatives for $\theta$ derivatives in the
lag variable. Hardy's inequality then supplies the factor
$r^{-\theta}$, leaving precisely the complex interpolation space
$X_{1-\theta}$ as the target.

\begin{proposition}\label{t3:weighted-orbit}
For every $0<\theta<1/2$,
\begin{equation}\label{t3:weighted-square}
 \|r\mapsto r^{-\theta}S_C(r)x\|_{\gamma(L^2(\R_+);X_{1-\theta})}
       \lesssim_\theta \|x\|_G,\quad x\in G.
\end{equation}
\end{proposition}

\begin{proof}
Take $x\in X_1$ and extend the orbit evenly by setting
$v_x(r)=S_C(|r|)x$. The traces from both sides equal $x$, so there
is no point mass at zero in the distributional derivative
$v_x'(r)=-\operatorname{sgn}(r)CS_C(|r|)x$.
Since $C\colon X_1\to X$ is an isometry and even extension has
operator norm $\sqrt2$ on $L^2$, the definition of $G$ gives
\[
 \|v_x\|_{\gamma(L^2(\R);X_1)}
   +\|v_x'\|_{\gamma(L^2(\R);X)}
 \lesssim \|x\|_G .
\]
Lemma~\ref{t3:mixed} thus bounds $J^\theta v_x$ in
$\gamma(L^2(\R);X_{1-\theta})$ by a constant times $\|x\|_G$.
Apply Lemma~\ref{t3:hardy} and restrict to the positive half-line.
For $\varphi\in C_c^\infty(0,\infty)$ extended by zero,
$\mathcal H_\theta^{\mathsf t}\varphi=J^{-\theta}(|r|^{-\theta}\varphi)$
is Schwartz, and
\[
 \langle J^\theta v_x,\mathcal H_\theta^{\mathsf t}\varphi\rangle
 =\langle v_x,|r|^{-\theta}\varphi\rangle
 =\int_0^\infty \varphi(r)r^{-\theta}S_C(r)x\,\mathrm dr .
\]
This proves \eqref{t3:weighted-square} on $X_1$. Since $X_1$ is
dense in $G$ and $S_C(r)\colon G\to X_1$ is uniformly bounded on the
support of each such $\varphi$, the same identity identifies the
extension to $G$.
\end{proof}

The range of $\theta$ in \eqref{t3:weighted-square} is sharp at its
upper end when $X\ne\{0\}$. For $0\ne x\in X_1$ choose $x^*\in X^*$
with $\langle x,x^*\rangle\ne0$. If $1/2\leq\theta<1$, then
$r^{-\theta}\langle S_C(r)x,x^*\rangle$ fails to belong to
$L^2(0,1)$ by continuity at zero.

\subsection{From singular orbits to stochastic convolutions}\label{sec:average}

To apply Lemma~\ref{p2:sampling} in $X_{1-\theta}$, we first transfer
the averaging inequality to the interpolation scale.

\begin{lemma}\label{t3:averaging}
For $0\leq\eta\leq1$ and every finite sequence $v=(v_j)_j$ in
$L^{p_0}(\R;X_\eta)$, the operator in \eqref{t3:averager} satisfies
\begin{equation}\label{t3:average-bound}
 \|\mathcal Av\|_{L^{p_0}(\R;\gamma(L^2(0,1);X_\eta))}
 \lesssim \|v\|_{L^{p_0}(\R;\gamma(\ell^2;X_\eta))}.
\end{equation}
\end{lemma}

\begin{proof}
At $\eta=0$ this is \eqref{p2:dyadic-average}. At $\eta=1$ apply the
same estimate to $(Cv_j)_j$, since $C$ commutes with the averages.
The bounded extensions on the two endpoint spaces agree by density
of finite sequences of $X_1$-valued simple functions in the smaller
space. Interpolation of Bochner spaces and \eqref{t3:gamma-interpolation}
with $H=\ell^2$ and $H=L^2(0,1)$ give \eqref{t3:average-bound}.
The interpolated operator agrees with \eqref{t3:averager} on finite
sequences by approximation in each coordinate. Indeed, Minkowski's
inequality gives convergence of the translated kernels in
$L^{p_0}(\R;L^2(0,1;X_\eta))$, hence in the Gaussian norm by type two.
\end{proof}

\begin{proposition}\label{t3:weighted-kernel}
Let $0<\theta<1/2$, $Y=X_{1-\theta}$ and $k_\theta(r)=r^{-\theta}S_C(r)$
for $r>0$. For $f\in L^{p_0}(\R;G)$,
\begin{equation}\label{t3:kernel-q}
 \|t\mapsto[r\mapsto k_\theta(r)f(t-r)]\|
       _{L^{p_0}(\R;\gamma(L^2(\R_+);Y))}
 \lesssim_\theta \|f\|_{L^{p_0}(\R;G)} .
\end{equation}
Let $p>2$, $0\leq\kappa<p/2-1$ and $w(t)=|t|^\kappa$. For an adapted
step process $g$ of bounded time support with finitely many finite-rank
values in $\mathcal L(U,X_1)$, we have
\begin{equation}\label{t3:V}
 \begin{aligned}
 V_\theta(t)&=\frac1{\Gamma(1-\theta)}
       \int_0^t k_\theta(t-s)g(s)\,\mathrm dW_s,\quad t>0,\\
 \|V_\theta\|_{L^p(\Omega\times\R_+,w;Y)}
       &\lesssim_{p,\kappa,\theta}
       \|g\|_{L^p(\Omega\times\R_+,w;\gamma(U,G))}.
 \end{aligned}
\end{equation}
\end{proposition}

\begin{proof}
The family $\{S_C(h):0\leq h\leq1\}$ is $R$-bounded on $X$
by \cite{KW04}*{Theorem~1.11} and on $X_1$ by commutation with $C$.
It is therefore $\gamma$-bounded at both endpoints. Interpolating
the diagonal maps $(y_j)\mapsto(S_C(h_j)y_j)$ on
$\gamma(\ell^2;X_i)$, $i=0,1$, by \eqref{t3:gamma-interpolation}
gives a $\gamma$-bound on $Y$ uniform in the $h_j\in[0,1]$.
The restriction of the semigroup to $Y$ is strongly continuous by
density of $X_1$.

The semigroup law gives \eqref{p2:sample-identity} for $k_\theta$.
Factoring off $S_C(r_0)\colon X\to Y$ for fixed $0<r_0<r$ gives
norm differentiability from $G$ to $Y$ at each positive lag and,
with $r_0=1/2$, exponential decay for $r\geq1$.
Proposition~\ref{t3:weighted-orbit} supplies \eqref{t3:weighted-square},
and Lemma~\ref{t3:averaging} supplies \eqref{t3:average-bound}.
The first part of Lemma~\ref{p2:sampling} with $F=G$ therefore gives
\eqref{t3:kernel-q} and $\|k_\theta(r)\|_{G\to Y}\lesssim_\theta r^{-1/2}$
near zero, hence for all $r>0$.
By interpolation of the analytic estimates on $X$ and $X_1$,
$\|CS_C(r/2)\|_{Y\to Y}\lesssim r^{-1}$. The identity
\[
 k_\theta'(r)=-\theta r^{-1}k_\theta(r)
              -2^{-\theta}CS_C(r/2)k_\theta(r/2)
\]
yields $\|k_\theta'(r)\|_{G\to Y}\lesssim_\theta r^{-3/2}$.
Since $G$ and $Y$ have type two and $Y$ is UMD,
\eqref{p2:weighted-transfer} gives \eqref{t3:V}. For the stated
inputs the integral exists in $L^p(\Omega;Y)$ at every $t>0$,
since $S_C$ is bounded on $Y$ and $2\theta<1$.
\end{proof}

\subsection{Volterra factorization}\label{sec:volterra}\label{sec:temporal-completion}

We next show that the deterministic factor gains the required time
regularity. On the whole line we equip $H^{\alpha,p}(\R,w;Y)$ with
the Bessel potential norm $\|J^\alpha F\|_{L^p(\R,w;Y)}$.

\begin{lemma}\label{t3:volterra}
Let $\Lambda$ be invertible and $R$-sectorial of angle less than
$\pi/2$ on a UMD space $Y$, with $-\Lambda$ generating an exponentially
stable analytic semigroup. For $0<\alpha<1$, define
\[
 (\mathcal W_\alpha F)(t)=\frac1{\Gamma(\alpha)}
      \int_{-\infty}^t(t-s)^{\alpha-1}e^{-(t-s)\Lambda}F(s)\,\mathrm ds .
\]
If $1<p<\infty$, $w\in A_p(\R)$ and $F\in L^p(\R,w;Y)$, the integral
converges absolutely for almost every $t$ and
\begin{equation}\label{t3:Volterra-bound}
 \|\mathcal W_\alpha F\|_{H^{\alpha,p}(\R,w;Y)}
       \lesssim\|F\|_{L^p(\R,w;Y)} .
\end{equation}
\end{lemma}

\begin{proof}
The kernel norm has a decreasing integrable majorant
$Kr^{\alpha-1}e^{-cr}$ on $(0,\infty)$. Hence the backward maximal
function of $\|F\|_Y$ controls the integral of the norm. This proves
absolute convergence almost everywhere and boundedness on
$L^p(\R,w;Y)$.

We may complexify $Y$. For smooth compactly supported finite-rank
inputs the Fourier symbol of $J^\alpha\mathcal W_\alpha$ is
\[
 M(\xi)=\frac{(1+\xi^2)^{\alpha/2}}{\Gamma(\alpha)}
          \int_0^\infty r^{\alpha-1}e^{-i\xi r}e^{-r\Lambda}\,\mathrm dr
       =(1+\xi^2)^{\alpha/2}(i\xi+\Lambda)^{-\alpha}.
\]
For $|\xi|\leq1$, apply the contraction principle to the coefficients
$(1+\xi^2)^{\alpha/2}e^{-i\xi r}$ in a Rademacher sum at fixed $r$.
Minkowski's inequality and exponential stability give
\[
 \mathcal R\big(\{M(\xi):|\xi|\leq1\}\big)
 \lesssim_\alpha \int_0^\infty
            r^{\alpha-1}\|e^{-r\Lambda}\|_{\mathcal L(Y)}\,\mathrm dr
 <\infty .
\]
For $\xi\ne0$ the resolvent formula for negative powers gives
\[
 |\xi|^\alpha(i\xi+\Lambda)^{-\alpha}
 =\frac{\sin(\pi\alpha)}{\pi}\int_0^\infty v^{-\alpha}
       |\xi|(|\xi|v+i\xi+\Lambda)^{-1}\,\mathrm dv .
\]
Indeed, this follows by inserting the Laplace representation of
the resolvent and integrating first in $v$. With
$\lambda=|\xi|v+i\xi$, the operators $\lambda(\lambda+\Lambda)^{-1}$
are $R$-bounded and $|\xi|/|\lambda|=(1+v^2)^{-1/2}$.
The integrability of $v^{-\alpha}(1+v^2)^{-1/2}$ thus gives an
$R$-bound for $M(\xi)$ on $|\xi|\geq1$. Differentiating the Laplace
integral in operator norm yields
\[
 \xi M'(\xi)
 =\alpha\frac{\xi^2}{1+\xi^2}M(\xi)
      -i\alpha M(\xi)\xi(i\xi+\Lambda)^{-1}.
\]
The resolvent bound and stability of $R$-bounds under products give
the required $R$-bound for $\xi M'(\xi)$. The weighted operator-valued
Mikhlin theorem \cite{FHL20}*{Theorem~3.5(a)}, with both weights
equal to $w$, proves \eqref{t3:Volterra-bound} on the dense class.
Since $J^{-\alpha}$ is bounded on $L^p(\R,w;Y)$, the $L^p$ estimate
already proved identifies the extension with the Bochner integral.
\end{proof}

\begin{proof}[Proof of Proposition~\ref{t3:main}]
We first work on $(0,T)$ with $w(t)=|t|^\kappa$ and $Y=X_{1-\theta}$.

\textit{Step~1. The part of $C$ in $Y$.}
Define $C_Yy=Cy$ on $\{y\in X_1:Cy\in Y\}$. For $z\in\rho(C)$
and $y\in Y$, the vector $x=(z-C)^{-1}y$ belongs to $X_1$ and
$Cx=zx-y\in Y$. Thus
\[
 (z-C_Y)^{-1}=(z-C)^{-1}|_Y,\quad z\in\rho(C),
\]
in particular at $z=0$. As in the proof of
Proposition~\ref{t3:weighted-kernel}, commutation with $C$ and
interpolation of diagonal maps transfer the resolvent bounds to
$\gamma$-bounds on $Y$. These are $R$-bounds since the UMD space
$Y$ has finite cotype. The restriction of $S_C$ to $Y$ is strongly
continuous and exponentially stable by density and interpolation.
Its Laplace transform identifies its generator as $-C_Y$. We may
therefore apply Lemma~\ref{t3:volterra} with $\Lambda=C_Y$.

\medskip\noindent
\textit{Step~2. Factorization for elementary data.}
Take $g$ as in Proposition~\ref{t3:weighted-kernel}, supported in
$(0,T)$, and let $\widetilde V_\theta$ be the zero extension from
$(0,T)$ of $V_\theta$ in \eqref{t3:V}. Since
$w\in A_{p/2}(\R)\subset A_p(\R)$, \eqref{t3:V} and
\eqref{t3:Volterra-bound} yield
\[
 \|\mathcal W_\theta\widetilde V_\theta\|_{L^p(\Omega;H^{\theta,p}(\R,w;Y))}
 \lesssim \|g\|_{L^p(\Omega\times(0,T),w;\gamma(U,G))}.
\]
We claim that $\mathcal W_\theta\widetilde V_\theta=u_g$ on $(0,T)$.
We verify the factorization of \cite{NVW12}*{Section~5} and
\cite{AV20}*{(7.4)} directly in $Y$.

Fix $0<t<T$. For $0<s<t$ and $0<r<t$, let
\[
 \Phi_s(r)=
 \begin{cases}
 (t-s)^{\theta-1}(s-r)^{-\theta}S_C(t-r)g(r),&r<s,\\
 0,& r\geq s .
 \end{cases}
\]
For each $s$ this process is progressive in $r$. To see that
$s\mapsto\Phi_s$ is strongly measurable with values in
$L^p(\Omega;L^2(0,t;\gamma(U,Y)))$, restrict first to
$s-r>\varepsilon$ and $t-s>\varepsilon$ and then use dominated
convergence as $\varepsilon\downarrow0$. With
$B_g=\|g\|_{L^\infty(\Omega\times(0,T);\gamma(U,Y))}$ we have
\[
 \int_0^t\|\Phi_s\|_{L^p(\Omega;L^2(0,t;\gamma(U,Y)))}\,\mathrm ds
 \lesssim_\theta B_g\int_0^t(t-s)^{\theta-1}s^{1/2-\theta}\,\mathrm ds
 \lesssim_\theta B_g\,t^{1/2}.
\]
The stochastic integral is bounded from the progressive subspace
of this space to $L^p(\Omega;Y)$ by \cite{AV25}*{Proposition~2.4}.
It therefore commutes with the Bochner integral in $s$.
Using the semigroup law before the interchange and the beta integral
afterwards gives, in $L^p(\Omega;Y)$,
\[
 (\mathcal W_\theta\widetilde V_\theta)(t)
 =\int_0^t
 \frac{\int_r^t(t-s)^{\theta-1}(s-r)^{-\theta}\,\mathrm ds}
      {\Gamma(\theta)\Gamma(1-\theta)}
 S_C(t-r)g(r)\,\mathrm dW_r
 =u_g(t).
\]
The same integrability estimate identifies this iterated integral
with the Bochner convolution almost everywhere on $\Omega\times(0,T)$.

\medskip\noindent
\textit{Step~3. Restriction and passage to general data.}
Since $w$ is an even $A_p$ weight and $Y$ is UMD,
\cite{LMV18}*{Propositions~3.2 and 5.6(1)} give
\[
 H^{\theta,p}(\R,w;Y)
 =[L^p(\R,w;Y),W^{1,p}(\R,w;Y)]_\theta
\]
with equivalent norms. Restriction is contractive at both endpoints.
This proves the estimate for $u_g$ in the interval space of
Definition~\ref{def:smr-time}. It includes $\theta=(1+\kappa)/p$,
since we extended the $L^p$ input of $\mathcal W_\theta$ by zero
before taking any fractional derivatives.

For a general $g$, use the adapted approximations $g_n$ from the
proof of Proposition~\ref{p2:full-spatial-criterion}, with finite-rank
values in $\mathcal L(U,X_1)$. By the estimate just proved,
$u_{g_n}$ is Cauchy in $L^p(\Omega;H^{\theta,p}(0,T,w;Y))$.
By the spatial estimate of the same proposition,
$u_{g_n}\to u_g$ in $L^p(\Omega\times(0,T),w;X_1)$.
Both spaces embed continuously into $L^p(\Omega\times(0,T),w;X)$,
so the limits agree.

For $u_f$, weighted deterministic maximal regularity
\cite{AV25}*{Theorem~3.4} controls the norm in
$L^p(0,T,w;X_1)\cap W^{1,p}(0,T,w;X)$ pathwise.
Apply the mixed derivative inequality \cite{AV22II}*{Lemma~2.4(3)}
with the couple $(X_1,X)$ and the same exponent and weight at both
endpoints. Since $[X_1,X]_\theta=Y$, this gives the required
$H^{\theta,p}(0,T,w;Y)$ estimate after integration in probability.

Finally, translate the data on $[a,b]$ by $a$ and extend them by zero
from $(0,b-a)$ to $(0,T)$. The estimates hold with the same constants
for the Brownian motion $W(a+r)-W(a)$ and filtration
$(\mathcal F_{a+r})_{r\geq0}$. Causality recovers both convolutions
upon restriction to $(0,b-a)$. Restriction is contractive at the two
interpolation endpoints, and translation is isometric since
$w_\kappa^a(a+r)=r^\kappa$. This proves \eqref{t3:target}.
\end{proof}

\section{The endpoint \texorpdfstring{$p=2$}{p = 2}}\label{sec:endpoint}

At $p=2$ the real interpolation space $R$ plays two roles. A noise
coefficient concentrated near the initial time tests whether $F$ embeds
into $R$, whereas a deterministic forcing that prescribes the terminal
value tests whether $R$ embeds into $Z$. For sufficiency, we realize
$R$ as a space of semigroup orbits. Translation of these orbits gives
both the spatial and the maximal estimate for the stochastic convolution
from a single martingale inequality. A separate test with stopped
Brownian motion shows what the noise alone requires of an $E$-valued trace.

Throughout this section, $X$ has martingale type two and
$C$ is a densely defined invertible sectorial operator on $X$ of angle
less than $\pi/2$. We assume that $S_C(t)=e^{-tC}$ is exponentially
stable and that $C$ has deterministic maximal $L^2$-regularity on finite
intervals. We put $R=(X,D(C))_{1/2,2}$ and take $F,Z,U,W$ as in
Theorem~\ref{p2:endpoint-original}.

\subsection{The noise space and the stochastic convolution}
\label{sec:endpoint-spatial}\label{sec:p2-spatial-endpoint}

By the semigroup characterization of real interpolation
\cite{AV25}*{(2.5)}, an element $x\in X$ belongs to $R$ precisely when
$CS_C(\cdot)x\in L^2(0,1;X)$, and the norm on $R$ is equivalent to
the sum of this orbit norm and $\|x\|_X$. In fact,
\begin{equation}\label{p2:endpoint-orbit-norm}
 \|x\|_R\simeq\|Jx\|_Y,\quad
 Y=L^2(\mathbb R;X),\quad
 (Jx)(r)=
 \begin{cases}
 CS_C(r)x,&r>0,\\
 0,&r\leq0.
 \end{cases}
\end{equation}
Indeed, analyticity and exponential stability control the tail of the
orbit on $(1,\infty)$. Conversely, integrating the derivative of
$S_C(2r)x$ gives
\[
 x=2\int_0^\infty S_C(r)CS_C(r)x\,\mathrm dr,
\]
so Cauchy--Schwarz yields $\|x\|_X\lesssim\|Jx\|_Y$. In particular,
$J(R)$ is closed in $Y$.

\begin{proposition}\label{p2:endpoint-spatial}
We have
\[
 (C,0)\in\SMR_{2,0}(F)
 \quad\Longleftrightarrow\quad
 U=\{0\}\ \text{or}\ F\hookrightarrow R.
\]
When $U\ne\{0\}$, these conditions are equivalent to the existence of
$K<\infty$ such that
\begin{equation}\label{p2:endpoint-bochner}
 \left(\int_0^1\|CS_C(r)x\|_X^2\,\mathrm dr\right)^{1/2}
 \leq K\|x\|_F,\quad x\in F.
\end{equation}
For every progressively measurable
$g\in L^2(\Omega\times(0,T);\gamma(U,R))$, the convolution
\[
 v(t)=(S_C\diamond g)(t)=\int_0^t S_C(t-s)g(s)\,\mathrm dW_s
\]
has a continuous $R$-valued version and satisfies
\begin{equation}\label{eq:endpoint-joint}
 \E\int_0^T\|Cv(t)\|_X^2\,\mathrm dt+
 \E\sup_{0\le t\le T}\|v(t)\|_R^2
 \lesssim \E\int_0^T\|g(s)\|_{\gamma(U,R)}^2\,\mathrm ds.
\end{equation}
\end{proposition}

\begin{proof}
\textit{Necessity.}
Suppose that $(C,0)\in\SMR_{2,0}(F)$ and $U\ne\{0\}$. Fix a unit vector $e\in U$.
For $x\in F$ and $0<\varepsilon<1$, take $f=0$ and
\[
 g_\varepsilon(s)h
 =\varepsilon^{-1/2}\mathbf1_{(0,\varepsilon)}(s)
                 \langle h,e\rangle_U x .
\]
The input norm is $\|x\|_F$. Write $u_\varepsilon$ for the solution
and $\zeta_\varepsilon=\varepsilon^{-1/2}W(\varepsilon)e$. The strong
equation at time $\varepsilon$ and the spatial bound yield
\[
 \|u_\varepsilon(\varepsilon)-\zeta_\varepsilon x\|_{L^2(\Omega;X)}
 \le\sqrt{\varepsilon}\,
       \|Cu_\varepsilon\|_{L^2(\Omega\times(0,1);X)}
 \lesssim\sqrt{\varepsilon}\,\|x\|_F.
\]
After time $\varepsilon$ the solution evolves by the deterministic
semigroup. For each fixed $t>0$, analyticity gives convergence of
$CS_C(t-\varepsilon)$ to $CS_C(t)$ in operator norm. Since
$\|\zeta_\varepsilon\|_{L^2(\Omega)}=1$, the preceding bound implies
\[
 \lim_{\varepsilon\downarrow0}
 \|CS_C(t-\varepsilon)u_\varepsilon(\varepsilon)\|_{L^2(\Omega;X)}
 =\|CS_C(t)x\|_X .
\]
For $t>\varepsilon$ the expression inside the norm is a version of
$Cu_\varepsilon(t)$. Extending it by zero to $t\le\varepsilon$ and
applying Fatou's lemma on $(0,1)$ gives \eqref{p2:endpoint-bochner}.
The interpolation formula and $F\hookrightarrow X$ identify this
bound with $F\hookrightarrow R$.

\medskip\noindent
\textit{A martingale of translated orbits.}
For a Banach space $B$ of martingale type two and a progressively
measurable square-integrable integrand $h$, we have
\begin{equation}\label{eq:endpoint-martingale-max}
 \E\sup_{0\le t\le T}
       \left\|\int_0^t h(s)\,\mathrm dW_s\right\|_B^2
 \lesssim_B \E\int_0^T\|h(s)\|_{\gamma(U,B)}^2\,\mathrm ds.
\end{equation}
For adapted step processes the terminal estimate follows by applying
martingale type two to the increments and computing their conditional
second moments. Doob's inequality and approximation give the stated
bound and continuity. See also \cite{NVZ11}*{Section~1 and Theorem~1.2}
for the corresponding maximal inequality for contraction semigroups
on $2$-smooth spaces. Estimate \eqref{eq:endpoint-martingale-max}
applies to $Y$ by integration of the
martingale type inequality in the orbit variable, and to $D(C)$
since $C\colon D(C)\to X$ is an isomorphism. For nonseparable $U$ we
may restrict to the separable noise support of the integrand as in
Proposition~\ref{p2:deterministic-reduction}.

We use the translation argument of Veraar and Weis
\cite{VW11}*{(2.2)}. For a related martingale construction with the
orbit $C^{1/2}S_C(\cdot)x$ under a two-sided square-function estimate,
see Veraar and van Winden \cite{VvW26}*{Proposition~2.1}. Here the
orbit $CS_C(\cdot)x$ in \eqref{p2:endpoint-orbit-norm} controls both
terms in \eqref{eq:endpoint-joint}.
Let $\mathcal T_t y(r)=y(r+t)$ on $Y$, and let $P_+$ denote
multiplication by $\mathbf1_{(0,\infty)}$. The translations form a
strongly continuous group of isometries, and
$P_+\mathcal T_tJ=JS_C(t)$ for $t\ge0$. For $G\in\gamma(U,R)$,
\begin{equation}\label{p2:endpoint-noise-orbit}
 \|\mathcal T_{-s}JG\|_{\gamma(U,Y)}^2
 =\int_0^\infty\|CS_C(r)G\|_{\gamma(U,X)}^2\,\mathrm dr
 \lesssim\|G\|_{\gamma(U,R)}^2.
\end{equation}
The equality follows by integrating the Gaussian second moment for
finite-rank operators and passing to the limit. The bound is the ideal
property applied to $J$. Hence
\[
 M(t)=\int_0^t\mathcal T_{-s}Jg(s)\,\mathrm dW_s
\]
is a continuous $Y$-valued martingale. Its integrand is progressive
by strong continuity of translations, first on finite-rank operators
and then by density. By \eqref{eq:endpoint-martingale-max},
$\E\sup_{t\le T}\|M(t)\|_Y^2$ is bounded by a constant times the
right-hand side of \eqref{eq:endpoint-joint}.

\medskip\noindent
\textit{Identification of the solution.}
We claim that the two terms in \eqref{eq:endpoint-joint} are controlled
by this martingale through the identities
\begin{equation}\label{eq:endpoint-translation}
 Cv=M(T)|_{(0,T)},\quad Jv(t)=P_+\mathcal T_t M(t).
\end{equation}
The first equality is in $L^2(\Omega\times(0,T);X)$ and the second
in $L^2(\Omega;\mathcal C([0,T];Y))$ after choosing a continuous version.

First take an adapted step input with finitely many finite-rank values
and columns in $D(C)$. At each $t$ the convolution can be taken in
$D(C)$. Passing the bounded map $P_+\mathcal T_t$ through the integral
and using $P_+\mathcal T_{t-s}J=JS_C(t-s)$ for $s\le t$ proves the
second identity at each fixed time. Its right-hand side is continuous
in $Y$ and belongs to $J(R)$ almost surely at all rational times.
Since $J(R)$ is closed, applying $J^{-1}$ gives a continuous $R$-valued
version of $v$.

For almost every $r\in(0,T)$, the restriction of $M(T)$ is represented by
\[
 \int_0^r CS_C(r-s)g(s)\,\mathrm dW_s=Cv(r).
\]
Indeed, stochastic integration into $L^2(0,T;X)$ agrees with integration
in $X$ for almost every $r$. This follows first for elementary
integrands and then by \eqref{eq:endpoint-martingale-max} and the
Gaussian norm identity used in \eqref{p2:endpoint-noise-orbit}. More
explicitly, for a column $x\in D(C)$ the kernel
$\mathbf1_{\{s<r\}}S_C(r-s)Cx$ is bounded on $(0,T)^2$, so approximation
by rectangular step functions in $L^2((0,T)^2;X)$ suffices.
Finally, applying $y\mapsto\int_0^t y(r)\,\mathrm dr$ to $M(T)$ gives
\[
 \int_0^t Cv(r)\,\mathrm dr
 =\int_0^t (I-S_C(t-s))g(s)\,\mathrm dW_s
 =\int_0^t g(s)\,\mathrm dW_s-v(t).
\]
By continuity this identity holds simultaneously for all $t$ almost
surely.

For general $g$ as in \eqref{eq:endpoint-joint}, approximate in
$L^2(\Omega\times(0,T);\gamma(U,R))$ by the preceding step inputs.
This is possible by density of $D(C)$ in $R$ and the adapted
approximation used in Proposition~\ref{p2:full-spatial-criterion}.
The two identities in \eqref{eq:endpoint-translation} give convergence
in $L^2(\Omega\times(0,T);D(C))$ and in
$L^2(\Omega;\mathcal C([0,T];R))$, respectively. The limits agree in
$X$, where \eqref{eq:endpoint-martingale-max} identifies the limit at
each time with $S_C\diamond g$ and allows passage to the limit in the
strong equation. This proves \eqref{eq:endpoint-joint}.

When $F\hookrightarrow R$, the ideal property now gives the required
estimate for noise in $\gamma(U,F)$. Deterministic maximal regularity
applied pathwise supplies the drift term and covers $U=\{0\}$ for
arbitrary $F$. On $[a,\tau]$ extend both inputs by zero after $\tau$
and translate the initial time to zero, using the filtration
$(\mathcal F_{a+r})_{r\ge0}$ and the increments $W(a+r)-W(a)$.
Applying the estimate on the fixed horizon $T$ and restricting the
solution to $[a,\tau]$ gives a bound independent of $a,\tau$.
Uniqueness follows pathwise from the homogeneous deterministic equation.
\end{proof}

\subsection{Terminal values and continuous traces}\label{sec:endpoint-trace}

\begin{proposition}\label{p2:endpoint-bullet}
We have
\[
 (C,0)\in\SMR^\bullet_{2,0}(F,Z)
 \quad\Longleftrightarrow\quad
 R\hookrightarrow Z
 \quad\text{and}\quad
 \bigl(U=\{0\}\ \text{or}\ F\hookrightarrow R\bigr).
\]
\end{proposition}

\begin{proof}
By Proposition~\ref{p2:endpoint-spatial} it remains to identify the
trace spaces. Every $x\in R$ can be attained at time $1$ by a
deterministic solution starting from zero. Indeed, take
$\chi\in C^\infty([0,1])$ vanishing near $0$ and equal to $1$ near $1$,
and put $v(t)=\chi(t)S_C(1-t)x$. By \eqref{p2:endpoint-orbit-norm},
$v\in W^{1,2}(0,1;X)\cap L^2(0,1;D(C))$, and
\[
 f(t)=v'(t)+Cv(t)=\chi'(t)S_C(1-t)x+2\chi(t)CS_C(1-t)x
\]
satisfies $\|f\|_{L^2(0,1;X)}\lesssim\|x\|_R$. For $g=0$, uniqueness
identifies the solution with $v$. Any continuous $Z$-valued version
therefore has terminal value $x$ in $X$ almost surely. The trace
estimate gives $x\in Z$ and $\|x\|_Z\lesssim\|x\|_R$.

For sufficiency, assume the spatial criterion and $R\hookrightarrow Z$.
By \eqref{eq:endpoint-joint} the stochastic convolution satisfies
the trace estimate in $L^2(\Omega;\mathcal C([0,T];R))$.
For the drift, the same estimate follows from deterministic maximal
regularity and \cite{AV25}*{Proposition~2.1(1)}. The embedding into
$Z$ gives the desired bound for the sum. Translation and zero
extension to a fixed horizon make the bound uniform over all
$[a,b]\subseteq[0,T]$.
\end{proof}

\subsection{Testing the trace with noise alone}\label{sec:noise-test}

The terminal-value argument in Proposition~\ref{p2:endpoint-bullet}
uses the freedom to choose $f$. To prove Theorem~\ref{p2:endpoint-original}(3)
we take $f=0$ and use one Brownian coordinate to test
$E=[X,D(C)]_{1/2}$. We give a quantitative form of the test, which
will also yield a sharp lower bound in Proposition~\ref{p2fe:main}.

\begin{proposition}\label{prop:noise-test}
Suppose $U\ne\{0\}$ and fix $T>0$. For every $x\in D(C^3)$ there is
a progressively measurable coefficient $g_x$ of rank at most one such
that $v_x=S_C\diamond g_x$ has continuous $D(C)$-valued paths and
\begin{equation}\label{eq:noise-test}
 \begin{aligned}
 \|g_x\|_{L^2(\Omega\times(0,T);\gamma(U,E))}&\lesssim\|x\|_R,\\
 \|x\|_E&\lesssim_T\|x\|_X+\E\sup_{0\le t\le T}\|v_x(t)\|_E .
 \end{aligned}
\end{equation}
\end{proposition}

\begin{proof}
We adapt the stopped Brownian motion argument of
\cite{VvW26}*{Lemmas~2.3 and~2.7}. The choice of coefficient below
allows the input cost to be measured in the real interpolation norm.

\textit{Step~1. Construction and input estimate.}
Let $B=(2C)^{1/2}$ and $P_r=e^{-rB}$. By the sectorial fractional
power calculus, $B^2=2C$ on $D(C)$ and $-B$ generates a bounded
analytic semigroup. In particular $P_r$ and $rBP_r$ are uniformly
bounded on $X$, hence on $D(C)$ by commutation and on $E$ by
interpolation. Use the norm $\|Cy\|_X$ on $D(C)$.
For $r>0$ put $D(r)=rB^2P_r$. Analyticity and commutation give
\[
 \begin{array}{ll}
 \|D(r)\|_{X\to X}\lesssim r^{-1},&
 \|D(r)\|_{X\to D(C)}\lesssim r^{-3},\\
 \|D(r)\|_{D(C)\to X}\lesssim r,&
 \|D(r)\|_{D(C)\to D(C)}\lesssim r^{-1}.
 \end{array}
\]
Interpolating in the target gives bounds $O(r^{-2})$ and $O(1)$
from $X$ and $D(C)$, respectively, to $E$. Thus
\[
 \|D(r)x\|_E\lesssim r^{-2}K(r^2,x),\quad
 K(t,x)=\inf_{y\in D(C)}\big(\|x-y\|_X+t\|Cy\|_X\big).
\]

Choose a unit vector $e\in U$, let $\beta=W e$, $b_s=1+\beta_s$,
$\tau=\inf\{s\geq0:b_s=0\}$ and $\sigma=\tau\wedge T$. For
$x\in D(C^3)$ set $D(0)x=0$ and define
\[
 g_x(s)h=\mathbf1_{\{s\leq\sigma\}}\langle h,e\rangle D(b_{s\wedge\sigma})x .
\]
The Green formula for Brownian motion killed at zero
\cite{VvW26}*{Lemma~2.3} gives
$\E\int_0^\tau a(b_s)\,\mathrm ds=2\int_0^\infty(1\wedge r)a(r)\,\mathrm dr$
for nonnegative Borel functions $a$. Hence
\[
 \E\int_0^T\|g_x(s)\|_{\gamma(U,E)}^2\,\mathrm ds
 \leq 2\int_0^\infty r\|D(r)x\|_E^2\,\mathrm dr
 \lesssim\int_0^\infty r^{-3}K(r^2,x)^2\,\mathrm dr
 \simeq\|x\|_R^2 .
\]
Here the last equivalence follows by setting $t=r^2$.

For fixed $x\in D(C^3)$ the function $r\mapsto D(r)x$ is continuous
and bounded on $[0,\infty)$ in $D(C^2)$. Indeed,
$C^2D(r)x=2rP_rC^3x$ near zero and $\|D(r)C^2x\|_X\lesssim
r^{-1}\|C^2x\|_X$ at infinity. In particular $g_x$ is progressive.
Since the columns of $Cg_x$ lie in $D(C)\hookrightarrow R$ and are
uniformly bounded there, applying \eqref{eq:endpoint-joint} to $Cg_x$
and then $C^{-1}$ gives $v_x\in L^2(\Omega;\mathcal C([0,T];D(C)))$.
As $g_x$ itself takes values in $\gamma(U,R)$, the identification
in the proof of Proposition~\ref{p2:endpoint-spatial} gives the strong
equation for $v_x$ in $X$.

\medskip\noindent
\textit{Step~2. A stopped identity.}
Write $v=v_x$ and set $H(r)=(I+rB)P_{2r}$, $H(0)=I$.
For $0<\varepsilon<1<L$ stop at the first exit of $b$ from
$(\varepsilon,L)$ or at $T$, whichever comes first. Up to this time,
apply the product rule to $P_{b_s}v(s)+\tfrac12 H(b_s)x$.
The drift terms containing $v$ cancel because $P_r''=2CP_r$.
The covariation contributes $-b_s B^3P_{2b_s}x\,\mathrm ds$, which
cancels the term from $H''(r)=4rB^3P_{2r}$. Thus
\[
 \mathrm d\big(P_{b_s}v(s)+\tfrac12 H(b_s)x\big)
 =-\big(BP_{b_s}v(s)+\tfrac12 BP_{2b_s}x\big)\,\mathrm d\beta_s .
\]
For rigor, approximate $P_r''$ uniformly in operator norm on
$[\varepsilon,L]$ by operator-valued polynomials and integrate twice
with matching initial values. Pairing with $X^*$ reduces the product
rule for the approximants to the scalar rule. The uniform convergence
of both derivatives and the $L^2$ bound on $\sup_s\|v(s)\|_{D(C)}$
justify passage to the limit in the drift and stochastic integral.
The stopped stochastic integral has mean zero.

Let $\varepsilon\downarrow0$ and $L\uparrow\infty$. The stopping
times tend to $\sigma$ by continuity of $b$. Both $P_r$ and $H(r)$
are uniformly bounded and strongly continuous on $E$ up to zero, by
density of $D(C)$ and the bounds in Step~1. Dominated convergence
therefore gives in $E$
\begin{equation}\label{eq:stopped-trace}
 2\E[P_{b_\sigma}v(\sigma)]=H(1)x-\E[H(b_\sigma)x].
\end{equation}

\medskip\noindent
\textit{Step~3. Recovering the trace.}
Set $p_T=\P(b_\sigma=0)=\P(\tau\leq T)>0$. The atom at zero in the
last expectation contributes $p_Tx$. Choose $\delta>0$ so small that
\[
 \P(0<b_\sigma<\delta)\sup_{r\geq0}\|H(r)\|_{E\to E}<p_T/2.
\]
For $r\geq\delta$, analyticity gives
$\sup_{r\geq\delta}\|H(r)\|_{X\to E}<\infty$ by factoring off $P_\delta$.
Taking norms in \eqref{eq:stopped-trace} and absorbing the contribution
from $(0,\delta)$ proves the second estimate in \eqref{eq:noise-test}.
\end{proof}

\subsection{Proofs of the endpoint and scalar criteria}

\begin{proof}[Proof of Theorem~\ref{p2:endpoint-original}]
Taking deterministic drift and zero noise in the spatial estimate
gives deterministic maximal $L^2$-regularity by
Lemma~\ref{lem:closed-operator-shift}(1). Under this assumption $-A$
generates an analytic semigroup \cite{Dore93}*{Theorem~2.2}, after
complexification if necessary. Choose $\omega>0$ large enough that
$C=A+\omega I$ is a stable shift. By
Lemma~\ref{lem:closed-operator-shift}(2) this shift preserves
deterministic maximal regularity and both stochastic properties.
The spaces $E$ and $R$ are unchanged up to equivalent norms.
Thus Propositions~\ref{p2:endpoint-spatial} and~\ref{p2:endpoint-bullet}
give (1) and (2).

For (3), the exponential change of variables preserves $f=0$.
On the given interval $[0,T]$ both exponential factors are bounded,
so the assumed maximal estimate holds for $C$ as well. Apply it to
the coefficient in Proposition~\ref{prop:noise-test}. By
\eqref{eq:noise-test} and Cauchy--Schwarz,
\[
 \|x\|_E
 \lesssim_T \|x\|_X+\|v_x\|_{L^2(\Omega;\mathcal C([0,T];E))}
 \lesssim_T \|x\|_R,\quad x\in D(C^3).
\]
Since $D(C)$ is dense in $R$ and $S_C(\varepsilon)$ approximates
the identity on $D(C)$ with range in $D(C^3)$, we get
$R\hookrightarrow E$. If $(A,0)\in\SMR_{2,0}(E)$, part~(1) gives
$E\hookrightarrow R$. Conversely, when $E=R$, part~(2) gives the
full trace estimate and hence the stated estimate with $f=0$.
\end{proof}

\begin{proof}[Proof of Theorem~\ref{cor:scalar-problem}]
The space $L^q(\mathcal O,\mu)$ is UMD of type two and satisfies
$(S_q)$ by Lemma~\ref{p2:dyadic-averaging}. A further positive shift
in \eqref{eq:shifted-criterion} yields a stable shift with the same
$R$-sectorial angle bound, as in the proof of Theorem~\ref{p2r:main}.
For $p>2$ apply that theorem with $F=E$. For $p=2$ take $F=Z=E$ in
Theorem~\ref{p2:endpoint-original}(1)--(2) and use the deterministic
characterization \cites{Weis01,KW04}.
\end{proof}

\section{Examples and comparison of input spaces}\label{sec:examples}

The spaces $[X,D(A)]_{1/2}$, $D(A^{1/2})$ and $(X,D(A))_{1/2,2}$
serve different purposes in stochastic maximal regularity. We first
compare the corresponding estimates on scalar $L^q$ spaces. We then
consider mixed norms, where even a bounded $H^\infty$ calculus and
a Gaussian orbit estimate can coexist with failure of the convolution
estimate.

\subsection{Functional calculus and fractional domains on scalar
\texorpdfstring{$L^q$}{Lq}}\label{sec:nonhinfty}\label{p2ef:section}

Both examples use the Rademacher projection on $X_R=L^q(0,1)$,
$2<q<\infty$, as in \cite{LM04}*{Remark~3.7}. For the Rademacher
functions $(r_n)$, Bessel's and Khintchine's inequalities show that
$Ph=\sum_{n\ge1}(\int_0^1 h r_n)r_n$ is a bounded projection onto
a copy of $\ell^2$. Write $Z_R=(I-P)X_R$ and fix an isomorphism
$\mathcal J\colon H\to PX_R$ from a complex Hilbert space. For a
densely defined invertible sectorial operator $B$ on $H$ of angle
less than $\pi/2$, set
\[
 A_0=(\mathcal JB\mathcal J^{-1})\oplus I_{Z_R},\quad
 D(A_0)=\mathcal JD(B)\oplus Z_R .
\]
The $R$-sectorial angle of $A_0$ is at most the sectorial angle of
$B$, since uniform bounds on $H$ imply $R$-bounds and the resolvent
on $Z_R$ is scalar. Both interpolation methods preserve this
decomposition by boundedness of the projections in both norms.

\begin{proposition}\label{r2:nonhinfty}
For every $2<q<\infty$ there is a densely defined invertible sectorial
operator $A$ on $X=L^q((0,1)\sqcup\mathbb N)$, with Lebesgue and
counting measure on the respective components, such that
\begin{enumerate}
\item $A$ is $R$-sectorial of angle less than $\pi/2$ and
$(A,0)\in\SMR^\bullet_{p,\kappa}$ for every $2<p<\infty$ and
$0\le\kappa<p/2-1$.
\item No positive shift of $A$ has a bounded $H^\infty$ calculus
of angle less than $\pi/2$.
\item $[X,D(A)]_{1/2}\nsubseteq (X,D(A))_{1/2,2}$.
Consequently, $(A,0)\notin\SMR_{2,0}$ whenever $U\ne\{0\}$.
\end{enumerate}
\end{proposition}

\begin{proof}
The two components of $X$ account for the two obstructions. For the
first, take $B$ from \cite{LV21}*{Remark~8.5(ii)}, so that $-B$
generates an exponentially stable analytic semigroup and $B$ has no
bounded $H^\infty$ calculus. A bounded calculus for $A_0+\lambda I$
with $\lambda>0$ would restrict, by similarity, to one for $B+\lambda I$.
If the latter calculus had angle less than $\pi/2$, choose $\alpha<\pi/2$
larger than this angle and both sectorial angles. On a contour
$\partial\Sigma_\phi$ with $\phi<\alpha$ above both sectorial angles,
\[
 (z-B)^{-1}-(z-B-\lambda I)^{-1}
 =-\lambda(z-B)^{-1}(z-B-\lambda I)^{-1}.
\]
The right-hand side is bounded near zero and decays as $O(|z|^{-2})$
at infinity. Contour integration therefore gives
\[
 \|\Psi(B)-\Psi(B+\lambda I)\|
 \lesssim_{\lambda,\phi}\|\Psi\|_\infty,
 \quad \Psi\in H^\infty_0(\Sigma_\alpha).
\]
The assumed calculus bound for $B+\lambda I$ would give a bounded
calculus for $B$ by \cite{AV25}*{Section~2.1}, a contradiction.

For the second component take $Y=\ell^q(\mathbb N)$ and
$(\Delta x)_n=2^n x_n$ on the domain $\{x\in Y:(2^nx_n)_n\in Y\}$.
This is the single-sequence version of \cite{LVVW26}*{(3.1)}.
The multiplier is closed, densely defined and invertible. For each
$0<\phi<\pi$ the symbols $z/(z-2^n)$ are uniformly bounded in $n$
and $z\notin\overline{\Sigma_\phi}$. Applying Khintchine's inequalities
coordinatewise gives $R$-sectorial angle zero. The functional calculus
is diagonal with entries $\Psi(2^n)$, so $\Delta$ has a bounded
$H^\infty$ calculus on every sector.

Write $b_n=2^{n/2}x_n$. Since $\Delta$ has isometric imaginary powers,
\cite{KW04}*{Theorem~15.28} identifies $[Y,D(\Delta)]_{1/2}$ with
$D(\Delta^{1/2})$, with norm equivalent to $\|b\|_{\ell^q}$.
The real interpolation norm is equivalent to $\|b\|_{\ell^2}$.
Indeed, in \eqref{p2:endpoint-orbit-norm} retain the $n$th coordinate
on the disjoint intervals $I_n=(2^{-n-1},2^{-n})$ to obtain
\[
 \int_0^\infty\|\Delta e^{-t\Delta}x\|_Y^2\,\mathrm dt
 \ge \sum_n |b_n|^2\int_{I_n}2^ne^{-2^{n+1}t}\,\mathrm dt
 =\tfrac12(e^{-1}-e^{-2})\|b\|_{\ell^2}^2 .
\]
The upper bound $\frac12\|b\|_{\ell^2}^2$ follows from
$\|\cdot\|_{\ell^q}\le\|\cdot\|_{\ell^2}$ and integration term by term.
Taking $b_n=n^{-1/2}$ separates the spaces.

Now let $A=A_0\oplus\Delta$ on $X=X_R\oplus_q Y$, with domain
$D(A_0)\oplus D(\Delta)$. The resolvent acts on each component
separately, so $A$ is invertible and $R$-sectorial of angle less than
$\pi/2$. Positive shifts preserve this angle bound, and
Theorem~\ref{p2r:main} gives (1). Restriction to the first component
proves (2). The vector $0\oplus x$ constructed on the second component
proves the noninclusion in (3), and Theorem~\ref{p2:endpoint-original}
gives the failure of spatial regularity.
\end{proof}

One can also obtain (1) componentwise from
\cite{AV25}*{Theorems~3.13--3.14}, using the Hilbert space result for
$B$ and the bounded calculus result for $\Delta$ and $I_{X_R}$,
with the latter restricted to $Z_R$. We next choose $B$ to separate
the two noise spaces in the estimates for $p>2$.

\begin{proposition}\label{p2ef:separation}
For every $2<q<\infty$ there is a densely defined invertible operator
$A$ of $R$-sectorial angle zero on $X=L^q(0,1)$ with the following
properties, where $E=[X,D(A)]_{1/2}$.
\begin{enumerate}
\item $(A,0)\in\SMR^\bullet_{p,\kappa}$ for every $2<p<\infty$ and
$0\le\kappa<p/2-1$.
\item For every $2\le p<\infty$ and every $T>0$, no uniform estimate
\begin{equation}\label{p2ef:fractional}
 \left\|A^{1/2}\int_0^\cdot e^{-(\cdot-s)A}G(s)\,\mathrm d\beta_s\right\|
       _{L^p(\Omega\times(0,T);X)}
 \lesssim \|G\|_{L^p(\Omega\times(0,T);X)}
\end{equation}
holds for progressively measurable inputs $G$ and scalar Brownian
motion $\beta$. The estimate fails even for constant deterministic inputs.
\item $D(A^{1/2})\nsubseteq E$.
\end{enumerate}
\end{proposition}

\begin{proof}
Let $B$ be the Schauder multiplier constructed in the proof of
\cite{AV20}*{Proposition~5.4}. It is invertible and sectorial of angle
zero, $S_B(t)=e^{-tB}$ is exponentially stable, and there is no bound
\begin{equation}\label{eq:bad-half-orbit}
 \|B^{1/2}S_B(\cdot)x\|_{L^2(\mathbb R_+;H)}
 \lesssim\|x\|_H,\quad x\in D(B).
\end{equation}
Taking $A=A_0$ for this choice of $B$ gives (1) by
Theorem~\ref{p2r:main}.

To prove (2), take $G(s)=\mathcal Jx$ with $x\in D(B)$. On this
component we can take the stochastic integral in $D(B)$ and pass
$B^{1/2}\colon D(B)\to H$ through the integral. For every
$t\in[T/2,T]$, the Hilbert space It\^o isometry and $p\ge2$ give
\[
 \|B^{1/2}S_B(\cdot)x\|_{L^2(0,T/2;H)}
 \le \left\|\int_0^t B^{1/2}S_B(t-s)x\,\mathrm d\beta_s
                                     \right\|_{L^p(\Omega;H)} .
\]
Taking the $L^p$ norm in $t$ and using \eqref{p2ef:fractional} through
the isomorphism $\mathcal J$ would bound the left-hand side by
$C_{p,T}\|x\|_H$. On $[T/2,\infty)$ this bound follows from exponential
stability and boundedness of $B^{1/2}S_B(T/2)$. Together the two bounds
would imply \eqref{eq:bad-half-orbit}.

For (3), suppose $D(A^{1/2})\subseteq E$. The inclusion would be
continuous by the closed graph theorem. On the Hilbert component,
complex and real interpolation at the midpoint agree for the Hilbert
couple $(H,D(B))$ \cite{AV25}*{(2.4)}. Hence
\[
 D(B^{1/2})\hookrightarrow[H,D(B)]_{1/2}=(H,D(B))_{1/2,2}.
\]
Applying \eqref{p2:endpoint-orbit-norm} to $B^{-1/2}x$ would again
give \eqref{eq:bad-half-orbit}, since
$BS_B(t)B^{-1/2}x=B^{1/2}S_B(t)x$.
\end{proof}

As in the introduction, setting $g=A^{-1/2}G$ identifies
\eqref{p2ef:fractional} with the spatial bound for noise in
$D(A^{1/2})$. Indeed, $A^{-1/2}v$ belongs to $D(A)$ exactly when
$v\in D(A^{1/2})$, in which case $A(A^{-1/2}v)=A^{1/2}v$.

\subsection{Spatial regularity without a continuous trace in
\texorpdfstring{$E$}{E}}\label{p2fe:section}

In Proposition~\ref{r2:nonhinfty}, $E\nsubseteq R$.
We now exhibit $E\subsetneq R$. Take $X=L^q(\mathbb T;\mathbb C)$,
$2<q<\infty$, with normalized measure on $\mathbb T=\R/(2\pi\mathbb Z)$.
Set $e_n(\xi)=e^{in\xi}$, $\lambda_n=2^{|n|}$ and
\[
 Qh=\sum_{n\in\mathbb Z}\lambda_n^{-1}\widehat h(n)e_n,\quad
 A=Q^{-1},\quad D(A)=QX .
\]
This is an even variant of the symbol $2^n$ in \cite{LM04}*{Example~2.5}
and \cite{Fackler14}*{Example~2.1.11}. Since $(\lambda_n^{-1})_n\in\ell^1$,
$Q$ is bounded. Fourier uniqueness gives injectivity, and the range
contains all trigonometric polynomials. Thus $A$ is closed, densely
defined and invertible.

Veraar and van Winden \cite{VvW26}*{Proposition~3.2, Lemma~3.3 and
(3.3)--(3.4)} use a trigonometric multiplier and Dirichlet kernels
to disprove a lower square-function estimate on weighted $L^2$.
For $A$ on unweighted $L^q$, we identify both orbit spaces and
determine the sharp dependence of the maximal estimate on the cutoff.

\begin{proposition}\label{p2fe:main}
For every $\omega\ge0$, $A+\omega I$ has $R$-sectorial angle zero.
The semigroup $S_A(t)=e^{-tA}$ is exponentially stable.
\begin{enumerate}
\item For $0<\theta<1$, $[X,D(A)]_\theta=D(A^\theta)$ with equivalent
norms.
\item For every trigonometric polynomial $x$,
\begin{equation}\label{p2fe:orbit}
 c\left(\sum_n\lambda_n|\widehat x(n)|^2\right)^{1/2}
 \le \|AS_A(\cdot)x\|_{L^2(\mathbb R_+;X)}
 \le C\left(\sum_n\lambda_n|\widehat x(n)|^2\right)^{1/2}.
\end{equation}
Consequently,
\begin{equation}\label{p2fe:trace}
 E\subsetneq R=G_A
 =\left\{x\in X:\sum_n\lambda_n|\widehat x(n)|^2<\infty\right\}.
\end{equation}
\item For every $U$, $(A,0)\in\SMR_{2,0}$ and $(A,0)\in\SMR^\bullet_{2,0}(E,R)$.
The $E$-valued trace estimate fails even for $g=0$ and deterministic
drifts bounded in $L^2(0,1;X)$.
\item Fix $U\ne\{0\}$ and $T>0$. For each integer $N\geq1$ put
$V_N=\operatorname{span}\{e_n:|n|\leq N\}$ and let $M_N(T)$ be the
least constant in
\[
 \|S_A\diamond g\|_{L^2(\Omega;\mathcal C([0,T];E))}
 \leq M_N(T)\,\|g\|_{L^2(\Omega\times(0,T);\gamma(U,E))}
\]
for all square-integrable progressive $g$ with
$\operatorname{Ran}g(s)\subseteq V_N$ almost everywhere. Then
\begin{equation}\label{eq:sharp-cutoff}
 c_{q,T}N^{1/2-1/q}\leq M_N(T)\leq C_{q,T}N^{1/2-1/q},
 \quad N\geq1,
\end{equation}
with positive constants independent of $U$ and the stochastic basis.
Noise of rank at most one suffices for the lower bound. For some progressively measurable
$g\in L^2(\Omega\times(0,T);\gamma(U,E))$, the convolution
$S_A\diamond g$ has no continuous $E$-valued version.
\end{enumerate}
\end{proposition}

\begin{proof}
\textit{Step~1. Resolvents and imaginary powers.}
Let $P_+$ be the Riesz projection onto the nonnegative frequencies,
$P_-=I-P_+$, and $M_k h=e^{ik\xi}h$. The Fourier projection onto
$|n|\le N$ is
\[
 P_N=M_{-N}P_+M_N-M_{N+1}P_+M_{-N-1}.
\]
Khintchine's inequalities extend the scalar bound for $P_+$ to a
coordinatewise bound on $L^q(\mathbb T;\ell^2)$. Since coordinatewise
modulations are isometries there, the square-function criterion on
$L^q$ gives $R$-boundedness of $\{P_N:N\ge0\}$.

Fix $0<\phi<\pi$ and $z\ne0$ with $|\arg z|\ge\phi$. The sequence
$m_j=z/(z-\omega-2^j)$ tends to zero. Since
$|z-r|\ge\sin(\phi/2)(|z|+r)$ for $r\ge0$,
\[
 \sum_{j\ge0}|m_j-m_{j+1}|
 \le\int_{1+\omega}^\infty\frac{|z|}{|z-r|^2}\,\mathrm dr
 \lesssim_\phi 1.
\]
By Abel summation the multiplier with symbol $m_{|n|}$ equals
$\sum_{j\ge0}(m_j-m_{j+1})P_j$. These multipliers lie in a fixed
multiple of the closed absolutely convex hull of the $P_j$ and hence
form an $R$-bounded family. Dividing by $z$ gives the operator $B_z$
with symbol $(z-\omega-\lambda_n)^{-1}$. The identity
$B_z=Q((z-\omega)B_z-I)$ shows that its range lies in $D(A)$.
Comparison of Fourier coefficients gives both inverse identities for
$z-\omega-A$. At $z=0$ invertibility follows from $A^{-1}=Q$ if
$\omega=0$ and from $-\omega\in\rho(A)$ otherwise. The same Abel
summation applied to $e^{-t2^j}$, whose total variation is $e^{-t}$,
yields $\|S_A(t)\|\lesssim_q e^{-t}$ for $t>0$.

For $\mathcal T_a h(\xi)=h(\xi+a)$ the eigenvector formula on
polynomials gives
\begin{equation}\label{p2fe:bip}
 A^{is}=P_+\mathcal T_{s\log 2}+P_-\mathcal T_{-s\log 2},
 \quad s\in\mathbb R .
\end{equation}
Since the right-hand side of \eqref{p2fe:bip} is uniformly bounded in $s$, density of
polynomials and closedness of $A^{is}$ give bounded imaginary powers
on $X$. Assertion (1) follows from \cite{KW04}*{Theorem~15.28}.

\medskip\noindent
\textit{Step~2. Identification of the interpolation and orbit spaces.}
For a polynomial $x$, write $b_n=\lambda_n^{1/2}\widehat x(n)$ and
$k_j(t)=2^{j/2}e^{-t2^j}$. Then
$AS_A(t)x=\sum_n b_n k_{|n|}(t)e_n$, with
\begin{equation}\label{p2fe:gram}
 \int_0^\infty k_j(t)k_l(t)\,\mathrm dt
 =\frac{2^{(j+l)/2}}{2^j+2^l}\le2^{-|j-l|/2}.
\end{equation}
The triangle inequality bounds $\|AS_A(t)x\|_q$ by
$\sum_n|b_n|k_{|n|}(t)$. Squaring and integrating gives the upper
bound in \eqref{p2fe:orbit} by Schur's test applied to
\eqref{p2fe:gram}, since each level $|n|$
occurs at most twice. For the lower bound, use
$\|\cdot\|_2\le\|\cdot\|_q$ and Parseval to obtain
\[
 \int_0^\infty\|AS_A(t)x\|_q^2\,\mathrm dt
 \ge\sum_n |b_n|^2\int_0^\infty k_{|n|}(t)^2\,\mathrm dt
 =\tfrac12\sum_n|b_n|^2 .
\]

Let $Q_{1/2}$ denote the multiplier with symbol $\lambda_n^{-1/2}$.
Since $\sum_n\lambda_n^{-1}<\infty$, Cauchy--Schwarz makes $Q_{1/2}$
a bounded injection from $L^2(\mathbb T)$ into $\mathcal C(\mathbb T)$.
Its restriction to $X$ is $A^{-1/2}$ by density. Assertion (1) gives
$E=Q_{1/2}L^q$ with $\|Q_{1/2}y\|_E\simeq\|y\|_q$. For polynomial $y$,
\eqref{p2:endpoint-orbit-norm} and \eqref{p2fe:orbit} give
$\|Q_{1/2}y\|_R\simeq\|y\|_2$. The projections $P_N$ converge strongly
on $X$ and commute with $A$ on $D(A)$. The polynomials are therefore
dense in $D(A)$ for the graph norm and hence dense in $R$.
Completion gives $R=Q_{1/2}L^2$ with the indicated norm equivalence.
In particular $E\subsetneq R$ since $L^q(\mathbb T)\subsetneq L^2(\mathbb T)$.
Type two and \eqref{p2:endpoint-orbit-norm} give $R\hookrightarrow G_A$.
Conversely, for $x\in G_A$ compose $J_Ax$ with the inclusion
$X\hookrightarrow L^2(\mathbb T)$. The resulting operator is
Hilbert--Schmidt. Taking its Fourier coordinates and using Parseval gives
\[
 \tfrac12\sum_n\lambda_n|\widehat x(n)|^2
 =\sum_n\int_0^\infty|\lambda_ne^{-r\lambda_n}\widehat x(n)|^2\,\mathrm dr
 \lesssim\|J_Ax\|_{\gamma(L^2(\R_+);X)}^2 .
\]
This proves \eqref{p2fe:trace}. In particular, Theorem~\ref{p2r:main}
allows noise in all of $R$ for $p>2$.

\medskip\noindent
\textit{Step~3. A sequence of terminal values.}
Step~1 and the deterministic resolvent criterion give maximal
$L^2$-regularity for $A$. Since $E\hookrightarrow R$,
Theorem~\ref{p2:endpoint-original} gives the claimed spatial and
$R$-valued trace estimates. To see the failure of the estimate in
$E$, put
\[
 y_N(\xi)=\sqrt{2/N}\sum_{n=1}^N\cos(n\xi),\quad
 x_N=Q_{1/2}y_N .
\]
Parseval gives $\|y_N\|_2=1$, while $\cos(n\xi)\ge1/2$ for
$1\le n\le N$ and $|\xi|\le\pi/(3N)$. Thus
\[
 \|x_N\|_R\simeq1,\quad
 \|x_N\|_E\simeq\|y_N\|_q\gtrsim_q N^{1/2-1/q}.
\]
The construction in Proposition~\ref{p2:endpoint-bullet} with $C=A$
produces deterministic drifts $f_N$ satisfying
$\|f_N\|_{L^2(0,1;X)}\lesssim\|x_N\|_R$ whose solutions have terminal
values $x_N$. The same construction with any $x\in R\setminus E$
produces a solution whose terminal value lies outside $E$. This proves
(3) and distinguishes the trace required in
\cite{AV25}*{Definition~3.8} from the deterministic trace in $R$.

\medskip\noindent
\textit{Step~4. The sharp growth of the maximal estimate.}
Let $\alpha=1/2-1/q$. If $z\in V_N$, then $A^{1/2}z\in V_N$.
For $y\in V_N$, Cauchy--Schwarz gives
$\|y\|_\infty\leq(2N+1)^{1/2}\|y\|_2$. Interpolating with $L^2$
and using Step~2, we obtain
\[
 \|z\|_E\simeq\|A^{1/2}z\|_q
 \leq (2N+1)^\alpha\|A^{1/2}z\|_2
 \lesssim_q N^\alpha\|z\|_R .
\]
For any square-integrable progressive $g$ with range in $V_N$, $v=S_A\diamond g$ has a
continuous $R$-valued version by $E\hookrightarrow R$ and
\eqref{eq:endpoint-joint}. Since $P_N$ commutes with $S_A$ and
$P_Ng=g$, we have $P_Nv(t)=v(t)$
almost surely at each fixed $t$. By boundedness of $P_N$ on $R$ and
continuity, this holds simultaneously for all $t$ almost surely.
Thus $v$ has continuous paths in $V_N$ and
\[
 \|v\|_{L^2(\Omega;\mathcal C([0,T];E))}
 \lesssim_q N^\alpha\|v\|_{L^2(\Omega;\mathcal C([0,T];R))}
 \lesssim_q N^\alpha\|g\|_{L^2(\Omega\times(0,T);\gamma(U,E))}.
\]
This proves the upper bound in \eqref{eq:sharp-cutoff}.

For the lower bound, apply Proposition~\ref{prop:noise-test} with
$C=A$ to $x_N\in V_N\subset D(A^3)$ from Step~3. The coefficient
$g_N=g_{x_N}$ has rank at most one and range in $V_N$, since
$D(r)=2rA e^{-r(2A)^{1/2}}$ preserves every Fourier mode. Write
$v_N=S_A\diamond g_N$. As $\|x_N\|_X\lesssim_q\|x_N\|_R\simeq1$
and $\|x_N\|_E\gtrsim_q N^\alpha$, \eqref{eq:noise-test} yields
\[
 \|g_N\|_{L^2(\Omega\times(0,T);\gamma(U,E))}\lesssim_q1,\quad
 \E\sup_{t\leq T}\|v_N(t)\|_E\geq c_{q,T}N^\alpha-C_{q,T}.
\]
The expectation is at most
$\|v_N\|_{L^2(\Omega;\mathcal C([0,T];E))}$. Thus
$M_N(T)\gtrsim_{q,T}N^\alpha$ for all sufficiently large $N$.
For the remaining $N$, choose a unit vector $e\in U$ and take
$g(s)h=\langle h,e\rangle e_0$. Since $Ae_0=e_0$, evaluation at
$t=T$ and the scalar It\^o isometry give
\[
 M_N(T)\geq
 \left(\frac{1-e^{-2T}}{2T}\right)^{1/2}>0 .
\]
Decreasing the lower constant to cover these finitely many $N$
proves \eqref{eq:sharp-cutoff}. Both tests use only one Brownian
coordinate, and the upper estimate uses the uniform bound in
\eqref{eq:endpoint-joint}.

\medskip\noindent
\textit{Step~5. Failure of continuity for noise alone.}
We use both moment estimates from Step~4. For
$Y_N=N^{-\alpha}\sup_{t\leq T}\|v_N(t)\|_E$ they give
$\E Y_N^2\leq C_T$ and $\E Y_N\geq c_T>0$ for all large $N$.
Cauchy--Schwarz on $\{Y_N>c_T/2\}$ gives
\[
 \P(Y_N>c_T/2)\geq\frac{(\E Y_N-c_T/2)^2}{\E Y_N^2}
 \geq\frac{c_T^2}{4C_T}.
\]

Suppose every input in the Banach space
$\mathcal H=L^2_{\rm prog}(\Omega\times(0,T);\gamma(U,E))$
gave a continuous $E$-valued version. By uniqueness of continuous
versions this would define a linear map
\[
 \mathcal H\longrightarrow L^0(\Omega;\mathcal C([0,T];E)),
 \quad g\longmapsto S_A\diamond g .
\]
Here $E$ is separable and the target is a complete metrizable vector
space for convergence in probability. The graph is closed, since
\eqref{eq:endpoint-joint} and $E\hookrightarrow R$ give convergence
in $L^2(\Omega;\mathcal C([0,T];R))$ whenever the inputs converge
in $\mathcal H$. The closed graph theorem for complete metrizable vector spaces
would imply continuity at zero. Yet $N^{-\alpha}g_N\to0$ in
$\mathcal H$ while $Y_N$ does not converge to zero in probability.
\end{proof}

The symbol of $Q$ is real and even. All the space identifications
restrict to real functions, and the drifts and noise coefficients
constructed from $x_N$ preserve real values. The same argument,
including the closed graph step on the real spaces, proves the
assertions over the real field.

\subsection{Mixed norms and the convolution hypothesis}
\label{sec:mixed-norm-counterexample}

Let $Y=\ell^{q_1}(\ell^{q_2})$ with $2<q_1,q_2<\infty$.
This is a UMD lattice of type two. Its $2$-concavification
$\ell^{q_1/2}(\ell^{q_2/2})$ has a UMD dual and hence a dual with the
Hardy--Littlewood property. Convolution with
$h_d^2=d^{-1}\mathbf1_{(0,d)}$ is dominated by twice the centered
maximal function, so \cite{NVW15R}*{Theorem~7.2} gives $(S_{p_0})$ for
every $p_0>2$. In particular, Theorem~\ref{p2r:main} applies.

When $q_1\ne q_2$, this space does not embed isomorphically into any
scalar $L^s$ with $2<s<\infty$. Indeed, a fixed column and a fixed row
give copies of $\ell^{q_1}$ and $\ell^{q_2}$, respectively. By the
Kadec--Pe{\l}czy\'nski dichotomy \cite{KP62}, the image of the unit
vector basis of any copy of $\ell^a$, $2<a<\infty$, in such an $L^s$
has a subsequence equivalent to the basis of $\ell^2$ or $\ell^s$.
This forces $a=s$.

At outer exponent two, the diagonal example of
\cite{LVVW26}*{Theorem~3.7} separates the orbit and convolution
estimates even when the two noise spaces agree.

\begin{example}\label{ex:mixed-norm}
Let $2<r<\infty$, $Y=\ell^2(\ell^r)$, and define
$(Cy)_{m,n}=2^ny_{m,n}$ for $m,n\ge1$ on
$D(C)=\{y\in Y:(2^ny_{m,n})_{m,n}\in Y\}$. The operator $C$ has
$R$-sectorial angle zero and a bounded $H^\infty$ calculus of angle
zero \cite{LVVW26}*{Lemma~3.2}. Thus $E=[Y,D(C)]_{1/2}=D(C^{1/2})$,
and the lattice square function gives, for every $x\in E$,
\[
 \|t\mapsto Ce^{-tC}x\|_{\gamma(L^2(\mathbb R_+);Y)}
 \simeq_Y\left\|\left(\int_0^\infty
                |Ce^{-tC}x|^2\,\mathrm dt\right)^{1/2}\right\|_Y
 =2^{-1/2}\|C^{1/2}x\|_Y .
\]
Nevertheless, for scalar Brownian motion $\beta$ and
$u_g(t)=\int_0^t e^{-(t-s)C}g(s)\,\mathrm d\beta_s$, the estimate
\[
 \|Cu_g\|_{L^p(\Omega\times(0,T);Y)}
 \le K\|g\|_{L^p(\Omega\times(0,T);E)}
\]
fails for every $2\le p<\infty$ and every $T>0$.
\end{example}

\begin{proof}
Since $C^{-1/2}\colon Y\to E$ is an isomorphism, substituting
$g=C^{-1/2}G$ gives $Cu_g=C^{1/2}u_G$ whenever $u_g\in D(C)$.
The proposed bound would therefore imply the fractional power
estimate on $(0,T)$, contrary to
\cite{LVVW26}*{Proposition~3.6 and Theorem~3.7}.
\end{proof}

Thus $\ell^2(\ell^r)$ fails $(S_{p_0})$ for every $p_0>2$ by
Theorem~\ref{p2r:main}, as in \cite{LVVW26}*{proof of Corollary~4.13}.
At $p=2$, deterministic maximal regularity holds, so
Theorem~\ref{p2:endpoint-original} gives
$E\not\hookrightarrow(Y,D(C))_{1/2,2}$.

\appendix

\section{A direct proof of the Gaussian orbit estimate}\label{p2ao:section}

We give an alternative proof of Proposition~\ref{p2ao:automatic} using
maximal $\gamma$-regularity. The main point is to extend
$x\in[X,D(C)]_{1/2}$ to a function of time whose derivative and image
under $C$ admit Gaussian bounds. We work over the complex field, using
complexification for real spaces as in Subsection~\ref{p2r:known-orbit}.

\begin{lemma}\label{p2ao:periodic}
Let $(Y_0,Y_1)$ be a compatible complex Banach couple and put
$E=[Y_0,Y_1]_{1/2}$. For every $x\in E$ there is a continuous
$2\pi i$-periodic function $G$ on $0\leq\Re z\leq1$ with values in
$Y_0+Y_1$, analytic in the interior, such that $G(1/2)=x$. Its boundary
curves $t\mapsto G(j+it)$ are continuous in $Y_j$ and satisfy
\[
 \sup_{t\in\R}\|G(j+it)\|_{Y_j}\leq K\|x\|_E,\quad j=0,1,
\]
with an absolute constant $K$.
\end{lemma}

\begin{proof}
For this special case of periodic interpolation
\cites{Cwikel78,Avni14}, take a Calder\'on strip function $F$ with
$F(1/2)=x$ and boundary norms at most $2\|x\|_E$. Set
\[
 h(z)=e^{z^2}\frac{e^z-1}{z},\quad h(0)=1,\quad
 G(z)=\sum_{k\in\mathbb Z}h(z-1/2+2\pi ik)F(z+2\pi ik).
\]
Since $|h(u+iv)|\lesssim e^{-v^2}$ for $|u|\leq1/2$, the series
converges uniformly on compact subsets of the closed strip in
$Y_0+Y_1$ and on compact boundary intervals in $Y_j$. The sum is
periodic and has the stated boundary estimates. At $z=1/2$ all terms
except $k=0$ vanish.
\end{proof}

\begin{lemma}\label{p2ao:lift}
Let $Y_1\hookrightarrow Y_0$ be a continuous embedding of complex Banach
spaces of type two and write $E=[Y_0,Y_1]_{1/2}$. Every $x\in E$ admits a
decomposition $x=\sum_{n\in\mathbb Z}x_n$ with $x_n\in Y_1$, absolutely
convergent in $Y_0$, such that
\begin{equation}\label{p2ao:coefficients}
 \|(e^{-n/2}x_n)_n\|_{\ga(\ell^2(\mathbb Z);Y_0)}
 +\|(e^{n/2}x_n)_n\|_{\ga(\ell^2(\mathbb Z);Y_1)}
       \leq K\|x\|_E.
\end{equation}
For $v_N(t)=\sum_{|n|\leq N}e^{-te^{-n}}x_n$ we have $v_N(0)\to x$
in $Y_0$ and
\begin{equation}\label{p2ao:lift-bound}
 \sup_N\bigl(\|v_N\|_{\ga(L^2;Y_1)}
                   +\|v_N'\|_{\ga(L^2;Y_0)}\bigr)
       \leq K\|x\|_E,
 \quad L^2=L^2(\R_+).
\end{equation}
Both sequences are Cauchy in their respective Gaussian spaces, and
$K$ depends only on the type two constants of $Y_0$ and $Y_1$.
\end{lemma}

\begin{proof}
Let $G$ be as in Lemma~\ref{p2ao:periodic}. With normalized measure
on $\mathbb T=\R/(2\pi\mathbb Z)$ write
\[
 a_n=\int_{\mathbb T}e^{-int}G(it)\,\frac{\mathrm dt}{2\pi},\quad
 b_n=\int_{\mathbb T}e^{-int}G(1+it)\,\frac{\mathrm dt}{2\pi}.
\]
By periodicity and Cauchy's theorem, the vertical integral of
$e^{-nz}G(z)$ over one period is independent of the real part of $z$.
Consequently the Fourier coefficients on the middle line are
\[
 x_n=\widehat{G(1/2+i\,\cdot)}(n)=e^{n/2}a_n=e^{-n/2}b_n .
\]
The boundary curves, as elements of $L^2(\mathbb T;Y_j)$, represent
Gaussian operators $T_a,T_b$ by type two. Their columns in the basis
$e^{-int}$ are $a_n,b_n$, so the boundary estimates give
\eqref{p2ao:coefficients}. For $n\leq0$ use boundedness of $a_n$ in
$Y_0$, and for $n>0$ use boundedness of $b_n$ in $Y_1\hookrightarrow Y_0$.
This proves absolute convergence in $Y_0$, and Fourier uniqueness on
the middle line identifies the sum with $G(1/2)=x$.

For the scalar functions $k_n(t)=e^{-n/2}e^{-te^{-n}}$,
\[
 \int_0^\infty k_n(t)k_m(t)\,\mathrm dt
 =\frac1{e^{(n-m)/2}+e^{(m-n)/2}}
 \leq e^{-|n-m|/2}.
\]
Schur's test on this Gram matrix shows that the synthesis operator
$B\colon\ell^2(\mathbb Z)\to L^2(\R_+)$, $Be_n=k_n$, is bounded.
Since
\[
 v_N(t)=\sum_{|n|\leq N}k_n(t)b_n,\quad
 v_N'(t)=-\sum_{|n|\leq N}k_n(t)a_n,
\]
the corresponding operators are $T_b\Pi_N B^*$ and $-T_a\Pi_N B^*$,
where $\Pi_N$ projects onto the indices $|n|\leq N$ and we used that
$k_n$ is real. The ideal property gives \eqref{p2ao:lift-bound}.
Finite-rank approximation gives $\|T(I-\Pi_N)\|_\gamma\to0$ for
$T=T_a,T_b$, which proves both Cauchy assertions.
\end{proof}

\begin{proof}[Direct proof of Proposition~\ref{p2ao:automatic}]
Apply Lemma~\ref{p2ao:lift} to $X_1\hookrightarrow X$, where
$\|y\|_{X_1}=\|Cy\|_X$. Write $S_C(t)=e^{-tC}$ and set
\[
 x^{(N)}=v_N(0),\quad f_N=v_N'+Cv_N,\quad w_N=S_C*f_N.
\]
Each $v_N$ is smooth with values in $D(C)$. Variation of constants gives
\begin{equation}\label{p2ao:finite-duhamel}
 S_C(t)x^{(N)}=v_N(t)-w_N(t),\quad t\geq0.
\end{equation}
By type two, $f_N\in L^2(\R_+;X)$ represents a Gaussian operator.
Maximal $\gamma$-regularity \cite{NVW15G}*{Theorem~3.3} gives an
operator $T_N$ with
\[
 \|T_N\|_{\gamma(L^2;X)}\leq M_C\|f_N\|_{\gamma(L^2;X)},\quad
 w_N(t)+T_N1_{(0,t)}=\int_0^t f_N(s)\,\mathrm ds .
\]
Here the convolution in that theorem agrees with the classical one
because the integrand belongs to $L^2(0,t;X)$ for every $t$.
By \eqref{p2ao:finite-duhamel}, $w_N$ is a classical solution.
Comparing the integrated equations gives
$T_N1_{(0,t)}=\int_0^t Cw_N(s)\,\mathrm ds$, which identifies $T_N$ with the
kernel $Cw_N$ by density of interval step functions. Thus
\begin{align*}
 \|CS_C(\cdot)x^{(N)}\|_{\gamma(L^2;X)}
 &\leq\|Cv_N\|_{\gamma(L^2;X)}+M_C\|v_N'+Cv_N\|_{\gamma(L^2;X)}\\
 &\leq (1+M_C)\|v_N\|_{\gamma(L^2;X_1)}
                 +M_C\|v_N'\|_{\gamma(L^2;X)}
 \leq K_C\|x\|_E .
\end{align*}
The first two inequalities also hold for differences. Hence
Lemma~\ref{p2ao:lift} gives convergence of the orbits in Gaussian norm.
Since $x^{(N)}\to x$ in $X$, analyticity gives locally uniform
convergence on $(0,\infty)$ to $CS_C(\cdot)x$. Testing against
$C_c^\infty(0,\infty)$ identifies the Gaussian limit and proves
\eqref{p2ao:automatic-orbit}.
\end{proof}

\section*{Acknowledgements}
This work was partially supported by the
National Key Research and Development Program of China
(Grant No.~2023YFC2206100), the National Natural Science Foundation
of China (Grant No.~12231008), and the Fundamental Research Funds
for the Central Universities (Grant No.~2026BRSXB003).

\section*{Declarations}
\noindent\textbf{Competing Interests.} The authors declare no competing interests.

\smallskip
\noindent\textbf{Data Availability.} No data were generated or analysed during this study.

\smallskip
\noindent\textbf{Declaration of AI use.} ChatGPT (OpenAI) was used to edit the English,
reorganize the manuscript, and assist in developing and checking
extensions of the argument, including the characterization of the
largest noise space and the trace test for the stochastic convolution
alone. The authors take full responsibility for the content and
conclusions of the manuscript.

\end{document}